\documentclass[12pt]{amsart}
\usepackage{amsmath,amsfonts,amsthm,amscd, amssymb,mathrsfs}
\usepackage{enumitem}
\usepackage{xcolor}
\usepackage[sort,nocompress]{cite}
\usepackage[hidelinks]{hyperref}
\usepackage{tikz, tikz-cd}
\usetikzlibrary{calc}
\usepackage{bm}
\newtheorem{theorem}{Theorem}[section]

\newtheorem{proposition}[theorem]{Proposition}
\newtheorem{lemma}[theorem]{Lemma}
\newtheorem{corollary}[theorem]{Corollary}
\theoremstyle{definition}
\newtheorem{definition}[theorem]{Definition}
\newtheorem{remark}[theorem]{Remark}

\newcommand{\p}{\partial}

\newcommand{\ot}{\otimes}

\newcommand{\id}{{\rm{id}}}

\newcommand{\PP}{\mathbb{P}}
\newcommand{\CC}{\mathbb{C}}

\newcommand{\ZZ}{\mathbb{Z}}

\newcommand{\GL}{{\rm{GL}}}

\newcommand{\Real}{{\rm{Re}\,}}

\newcommand{\w}{\omega}

\newcommand{\vphi}{\varphi}

\newcommand{\Pic}{{\rm{Pic}}}

\newcommand{\et}{\chi_{\mathrm{top}}}

\newcommand{\sHom}{\mathcal{H}\!om}

\newcommand{\NS}{\operatorname{NS}}

\newcommand{\tr}{\operatorname{tr}}

\renewcommand{\hat}{\widehat}
\renewcommand{\tilde}{\widetilde}

\DeclareMathOperator{\Hom}{Hom}

\newcommand{\End}{\operatorname{End}}

\newcommand{\OO}{\mathcal O}

\newcommand{\diag}{\operatorname{diag}}
\usepackage[letterpaper]{geometry}
\numberwithin{equation}{section}
\begin{document}

\title[K3 surfaces and the six-sphere]{K3 surfaces and the six-sphere}
\author{Jeff Viaclovsky}
\address{Department of Mathematics, University of California, Irvine, USA}
\email{jviaclov@uci.edu}
\date{December 21, 2026.}

\begin{abstract}
Using McMullen's example of a K3 surface with an automorphism of positive entropy, we construct complex structures on the six-sphere with algebraic dimension zero. Our construction also produces complex structures of algebraic dimension zero on connected sums of copies of $S^3\times S^3$.
\end{abstract}
\maketitle
\tableofcontents

\section{Introduction}
The complex structures on $S^6$ arising in the Alp\"oge-Claude construction \cite{AC,EngelArxiv} and in \cite{LR26,Via,Combs,Log} all admit a holomorphic mapping to $\PP^1$ with general fiber a complex $2$-torus, and have algebraic dimension one.
A natural question is whether there exist complex structures on $S^6$ with algebraic dimension zero. We answer this question affirmatively and moreover obtain analogous examples on connected sums of copies of $S^3 \times S^3$. In the following, we use the convention that $0 \# (S^3\times S^3)=S^6$.

\begin{theorem}
\label{main}
For any nonnegative integers $k, N_1, N_2$ and sufficiently small positive real number $u$, the manifold ${k\#(S^3\times S^3)}$ admits a complex structure of algebraic dimension zero. The resulting threefolds $X=X_{k,N_1,N_2}(u)$ have the following properties.
\begin{enumerate}[label=\textup{(\roman*)}]
\item The Kodaira dimension of $X$ is zero and the canonical
bundle has infinite order.
\item $X$ contains a Hopf surface $H$ and a smooth curve $D$
of genus $k$, disjoint from $H$.
\item $X$ admits an effective holomorphic $\CC^*$-action
with fixed point set $D$.
\item If $X_{k,N_1,N_2}(u)$ and $X_{k,N_1',N_2'}(u')$
are biholomorphic, then $(N_1, N_2, u) = (N_1', N_2', u')$.
\end{enumerate}
\end{theorem}

\subsection{The construction}
In his description of the Alp\"oge-Claude construction
\cite[Section~2]{EngelArxiv}, Engel uses an automorphism
of a rational elliptic surface given by translation by
a section of the elliptic fibration. Since the automorphism
preserves each fiber, one can remove a fiber and still
have an automorphism of the complement, over which Engel
performs his quotient construction. Furthermore, the
projection to $\PP^1$ descends to the quotient, giving
rise to nonconstant meromorphic functions on the
resulting threefold. More generally, any meromorphic function on the surface
which is invariant under the automorphism would descend
to the quotient. 

To obtain a threefold of algebraic
dimension zero, it is therefore natural to consider a
surface automorphism which preserves no nonconstant
meromorphic function. However, such an automorphism need not preserve any curve. 
Indeed, in the examples we will consider, every irreducible curve has infinitely 
many distinct translates under the automorphism. So there 
is no curve to remove in order to obtain an automorphism of the complement. 

In our construction, we start with a compact complex surface
$S$, an automorphism $G:S\to S$, and a smooth irreducible curve 
$C$ on $S$. We will moreover assume that there is a line bundle 
$M\in\Pic(S)$ and a homomorphism
$\vphi:G^*M\to M$ with $\operatorname{div}(\vphi)=C$.
This homomorphism is analogous to the linearization in
\cite[Corollary~2.2]{EngelArxiv}. However, our construction takes place  
over the entire surface $S$, without removing $C$ or any of its translates $G^j(C)$
for $j \in \ZZ$. 

We consider a family of annuli over $S$
locally modeled on $xy=u\vphi(p)$, where $u$ is a small positive real number.
Over each point of $C$, these annuli degenerate into
a pair of discs intersecting at a normal crossing point. Since $\vphi$
vanishes simply along $C$, the total space of this family
is smooth. Every fiber has two boundary circles, including 
the singular fibers over $C$, so we can identify the inner 
boundary over $p$ with the outer boundary over $G(p)$. 
In the resulting threefold $V$, the normal crossing points trace out a curve~$D$ 
which is biholomorphic to~$C$.

Since the identification takes us from $p$ to $G(p)$, we
generally lose the projection to $S$. However, any $G$-invariant
meromorphic function on $S$ gives rise to a meromorphic function
on $V$. We will show in Section~\ref{alg} that every meromorphic
function on $V$ arises in this way. It turns out that the very
condition which caused the difficulty mentioned above, namely
that $C$ has infinitely many distinct translates, is the key
to proving that $a(V)=0$.

Over a fixed point $p_0$ of $G$ away from $C$, we
identify the two boundary circles of the same annulus,
giving an elliptic curve $E\subset V$.
In \cite[(1.11)--(1.12) and Theorem~1.13]{Tsuji},
Tsuji constructed complex structures on $S^3\times S^3$
by replacing an elliptic curve in a Hopf threefold by
a Hopf surface. In Section~\ref{hopf}, we show that
such a replacement can be carried out in any compact
complex threefold provided that the elliptic curve
has a flat holomorphic normal bundle. We call this
replacement a \emph{Hopf transformation}.
This condition is satisfied by $E$, so after this Hopf transformation,
we obtain a compact complex threefold $X$ containing a Hopf surface $H$
with $X\setminus H$ biholomorphic to $V\setminus E$.
Any meromorphic function on $X$ therefore gives a meromorphic
function on $V$, since $E$ has complex codimension $2$ in $V$.
In particular, if $a(V)=0$, then $a(X)=0$.

\subsection{How K3 surfaces arise}
We next ask how to choose the surface $S$ and the
automorphism $G$ so that $X$ is simply connected and
$H_2(X,\ZZ)=0$.
In Section~\ref{topology}, we will show that if $S$ is simply connected, then
so is $X$, and
\begin{align*}
 H_2(X,\ZZ)\simeq \frac{H^2(S,\ZZ)}{(1-G^*)H^2(S,\ZZ)}.
\end{align*}
Consequently, we would like the mapping
\begin{align}\label{oneminus}
 1-G^*:H^2(S,\ZZ)\longrightarrow H^2(S,\ZZ)
\end{align}
to be an isomorphism. But $G^*$ fixes the first Chern class
of the canonical bundle of $S$, so this class must vanish.
Since $S$ is simply connected, it follows that $S$ must be a K3
surface.

We are therefore led to look for an automorphism of a K3 surface
$S$ for which \eqref{oneminus} is an isomorphism. In
Section~\ref{mcmapplication}, we will see that an example
of McMullen~\cite{McM} has precisely this property.
On this K3 surface, the same condition enables us to find
the line bundle $M$ in the first place and implies that
$C$ has infinitely many distinct translates.
It remains to find smooth irreducible curves of every
genus on this particular K3 surface which miss a fixed
point $p_0$ of the automorphism. We do this in
Subsection~\ref{highergenus}. Since
\begin{align*}
 \et(X)=\et(V)=\et(C)=2-2k,
\end{align*}
a rational curve gives the six-sphere, and a curve of
genus $k\geq1$ gives the connected sum of $k$ copies of
$S^3\times S^3$, as we will see in Section~\ref{mcmapplication}.

\subsection{Parameters in the construction}
We next explain the role of the parameters appearing in
Theorem~\ref{main}, as well as some additional choices
involved in the construction.

\begin{enumerate}[label=\textup{(\roman*)}]

\item As just explained, the parameter $k$ is the genus of the curve $C$, 
and is also the number of summands of $S^3 \times S^3$ in the connected sum. 

\item In performing the Hopf transformation, we have some
freedom to twist the two normal directions to the elliptic
curve $E$. These twists are determined by the nonnegative
integers $N_1$ and $N_2$. Varying $N_1$ and $N_2$ changes
the Hopf surface which is glued in, but preserves the
biholomorphism class of the complement, somewhat akin to
a logarithmic transformation.

\item The parameter $u$ appears in the local equation
$xy=u\vphi(p)$ for the family of annuli. By
Theorem~\ref{main}~(iv), varying $u$ with all other data
fixed gives uncountably many pairwise non-biholomorphic
threefolds.

\item For $k>0$, we can also vary the curve $C$ in its
linear system $|C|$. By the adjunction formula and the
vanishing of $H^1(S,\OO_S)$, we have $\dim |C|=k$.
\end{enumerate}

We expect that one can obtain $k+1$ independent
infinitesimal deformations of $X$ by varying $C$ in
its linear system and allowing $u$ to vary in a small
complex disc about its chosen positive value.
We leave the study of the small deformations of these
threefolds to future work.

\subsection{Comparison with other examples}

The vanishing of the algebraic dimension distinguishes
our complex structures on $S^6$ from
the examples mentioned above.

The first complex structures on $S^3\times S^3$ were
constructed by Calabi and Eckmann~\cite{CE}. Of the many
subsequent constructions, the one most closely related
to ours is due to Tsuji~\cite{Tsuji}. To the author's
knowledge, the complex structures obtained here for
$k=1$ are new.

For $k\geq 2$, the manifolds $k \#(S^3\times S^3)$
admit complex structures with trivial canonical bundle.
The original construction, due to Clemens and elaborated on by Friedman,
gives examples for $k \geq 103$~\cite{Friedman91,Friedman}.
Lu and Tian subsequently
treated the remaining cases $2\leq k\leq 102$~\cite{LuTian}.
Since the canonical bundle of $X$ has infinite order,
none of our examples are biholomorphic to a Clemens threefold.

\subsection{Outline}
In Section~\ref{construction}, we construct the threefold
$V$ associated with a surface automorphism and describe
its holomorphic $\CC^*$-action.
In Section~\ref{alg}, we determine the field of meromorphic
functions on $V$ and give a sufficient condition for
$a(V)=0$.
In Section~\ref{hopf}, we prove a general theorem on Hopf
transformations and show that they preserve the plurigenera.
The proof that the complex structure extends across the
Hopf surface is given in Appendix~\ref{hopfappendix}.
In Section~\ref{replacement}, we apply the Hopf transformation
to the elliptic curve $E\subset V$ to obtain the threefold $X$.
We study the topology of $V$ and $X$ in
Section~\ref{topology}, which leads us to consider
automorphisms of K3 surfaces.
Finally, in Section~\ref{mcmapplication}, we apply the
construction to an automorphism of a K3 surface due to
McMullen. We prove the existence of suitable smooth curves of every genus
on this surface, determine the plurigenera of the resulting
threefolds, and complete the proof of Theorem~\ref{main}.

For background on several complex variables and complex
manifolds, we refer the reader to~\cite{GH,GR}, and for
the theory of compact complex surfaces to~\cite{BHPV}.

\subsection{AI Statement}
This paper grew out of discussions between the author 
and OpenAI's ChatGPT. Over the course of this work, the author used several models, 
most recently those in the GPT-6 Astra family. ChatGPT suggested the generalization 
of Tsuji's construction to elliptic curves with flat normal bundle and pointed out that McMullen's K3 surface and its automorphism have the properties needed
for our construction. The author proposed several extensions of the initial 
approach that led to a more general quotient construction and to the present 
formulation of the main results. 
ChatGPT conducted an extensive literature search, prepared a short initial draft, 
and suggested preliminary arguments for several of the proofs. Its contributions 
were particularly important in the proof of Proposition~\ref{curveexist}
and in Appendix~\ref{hopfappendix}.
The author has verified the arguments and takes full responsibility
for the contents of the paper.

\subsection{Acknowledgements}
This work was supported in part by NSF Grant \mbox{DMS-2404195}.

\section{The quotient construction}
\label{construction}
The idea of our construction is to carry out the identification described
in the introduction in two steps. We first glue together
infinitely many copies of the family of annuli, identifying
the inner boundary over $p$ in one copy with the outer
boundary over $G(p)$ in the next. In this way we obtain
a complex threefold $\widetilde V(u)$ which still admits
a holomorphic projection to~$S$. Taking the quotient by
the shift from one copy to the next gives the desired
compact complex threefold $V(u)$.

\subsection{The family of annuli}

Let $S$ be a compact connected complex surface, $G:S\to S$
an automorphism, and $C$ a nonempty smooth irreducible
curve on $S$. Assume that there exists a holomorphic line
bundle $M$ over $S$ satisfying
\begin{align}\label{line}
 \sHom(G^*M,M)\simeq M\ot (G^*M)^{-1}\simeq\OO_S(C).
\end{align}
Choose a homomorphism $\vphi:G^*M\to M$ with divisor $C$.
In other words, for each $p\in S$, we have a linear mapping
\begin{align*}
 \vphi(p):M_{G(p)}\longrightarrow M_p
\end{align*}
which depends holomorphically on $p$ and vanishes simply
along $C$. Whenever we specify a fixed point $p_0$ of $G$
away from $C$, we normalize $\vphi$ so that $\vphi(p_0)=1$.

Let $u>0$ be a free real parameter in our construction. We have a holomorphic
mapping $f:M\to M$ given by
\begin{align}\label{bundlemap}
 f(G(p),w)=(p,u\vphi(p)w).
\end{align}
Notice that $f$ covers $G^{-1}$. If $\vphi$ were nowhere
vanishing, then $f$ would be a biholomorphism of $M$,
and we could consider the $\ZZ$-action generated by $f$
on the complement of the zero section. The problem is
that if $p\in C$, the mapping \eqref{bundlemap} takes
the entire fiber over $G(p)$ to the origin in $M_p$.

We can remedy this by introducing a second fiber
coordinate. Indeed, if $x=u\vphi(p)w$ and $w\ne0$, let
$y=1/w$, by which we mean the unique element of the
dual line $M_{G(p)}^\vee$ satisfying $y(w)=1$.
The equation $x=u\vphi(p)w$ can then be written as
\begin{align*}
 x\otimes y=u\vphi(p)\in\Hom(M_{G(p)},M_p).
\end{align*}
The mapping on the left takes $v$ to $y(v)x$,
so the two mappings agree on the basis vector $w$.
Notice that even when $p\in C$, we can still recover
$w$ from the second coordinate $y$.

We are thus led to consider the hypersurface
\begin{align}\label{Wdef}
 \mathcal W(u)=\big\{(p,x,y)\ \big|\
 p\in S,\ x\in M_p,\ y\in M_{G(p)}^\vee,
 \ x\otimes y=u\vphi(p)\big\}
\end{align}
in the total space of $M\oplus(G^*M)^\vee$. Let
$\pi:\mathcal W(u)\to S$ denote the projection
$\pi(p,x,y)=p$.

In local frames we will simply write the defining equation
of $\mathcal W(u)$ as
\begin{align*}
 xy=u\vphi(p).
\end{align*}
Notice that although the fibers of $\pi$ over points of
$C$ are singular, the total space $\mathcal W(u)$ is
nonsingular. Indeed, since $\vphi$ vanishes simply along
$C$, we can choose local holomorphic coordinates $(z_1,z_2)$
on $S$ near any point of $C$ so that $z_1=u\vphi(p)$.
The equation then becomes $xy=z_1$, so $(x,y,z_2)$ are
local holomorphic coordinates on $\mathcal W(u)$, even
at the points where $x=y=0$.
The space $\mathcal W(u)$ is also connected, since
the open dense subset $x\ne0$ is biholomorphic to the
complement of the zero section in $M$.

To see how the family of annuli mentioned in the
introduction arises, choose a Hermitian metric $h$ on
$M$ and take $u$ sufficiently small so that
\begin{align}\label{smallu}
 u\cdot\max_S|\vphi|<1/4.
\end{align}
For $r\geq1$, let
\begin{align}\label{annuli}
 \mathcal A(r)=\big\{(p,x,y)\in\mathcal W(u)
 \ \big|\ |x|<r,\ |y|<r\big\},
\end{align}
where we use the induced Hermitian metric on the dual
bundle. Over a point $p\notin C$, the fiber of
$\mathcal A(r)$ is the annulus
\begin{align*}
 \frac{u|\vphi(p)|}{r}<|x|<r.
\end{align*}
Over a point $p\in C$, the equation becomes $xy=0$,
so the annulus has degenerated into two discs meeting
at a single point. The important observation is that
we still have two boundary circles, one given by
$|x|=r$ and the other by $|y|=r$.

\subsection{The infinite cyclic covering and the quotient}
\label{cycliccover}

We would like to identify the boundary circle $|y|=1$
over $p$ with the boundary circle $|x|=1$ over $G(p)$.
Recall that $y=1/w$, where $w$ is a vector over $G(p)$.
Thus the point $(p,x,y)$ should be identified with
the point $(p',x',y')$ satisfying
\begin{align}\label{gluing}
 p'=G(p), \quad y(x')=1.
\end{align}
Notice that these conditions make sense independently
of the choice of a Hermitian metric.

We will use \eqref{gluing} to glue together infinitely
many copies of $\mathcal W(u)$. More precisely, let
\begin{align*}
 \widetilde V(u)=
 \left(\coprod_{j\in\ZZ}\{j\}\times\mathcal W(u)\right)
 \bigg/\!\sim,
\end{align*}
where the equivalence relation is generated by
\begin{align*}
 (j,p,x,y)\sim(j+1,p',x',y')
\end{align*}
whenever \eqref{gluing} holds. Since we use the same
identification between each pair of consecutive copies,
we have a natural shift mapping
\begin{align*}
 T([j,p,x,y])=[j+1,p,x,y].
\end{align*}
Furthermore, since the identification from copy $j$
to copy $j+1$ covers $G$, we have a well-defined
projection
\begin{align*}
 \Pi:\widetilde V(u)\longrightarrow S, \quad \Pi([j,p,x,y])=G^{-j}(p),
\end{align*}
satisfying $\Pi\circ T=G^{-1}\circ\Pi$.

We now define
\begin{align*}
 V(u)=\widetilde V(u)/\langle T\rangle
\end{align*}
and denote the quotient mapping by
$\widetilde q:\widetilde V(u)\to V(u)$. We next show
that this construction gives the desired compact
complex threefold.

\begin{proposition}\label{quotient}
For $u>0$ satisfying \eqref{smallu}, $\widetilde V(u)$
is a connected Hausdorff complex threefold, and $T$
generates a free and properly discontinuous $\ZZ$-action
by biholomorphisms. The projection $\Pi$ is holomorphic,
and $V(u)$ is a compact complex threefold.

The restriction of $\widetilde q$ to any one of the
copies of $\mathcal W(u)$ gives the same surjective
local biholomorphism
\begin{align*}
 q:\mathcal W(u)\longrightarrow V(u).
\end{align*}
Furthermore, $V(u)$ is obtained from the compact region
\begin{align}\label{domainQ}
 Q=\overline{\mathcal A(1)}
 =\big\{(p,x,y)\in\mathcal W(u)\ \big|\
 |x|\leq1,\ |y|\leq1\big\}
\end{align}
by identifying its two boundary components according to
\eqref{gluing}.
\end{proposition}

\begin{proof}
We first write down the identification \eqref{gluing}
explicitly. Since $x'=1/y$, the other coordinate $y'$
is determined by the equation
$x'\otimes y'=u\vphi(G(p))$. Applying $y$ to both
sides gives $y'=u\,y\circ\vphi(G(p))$. Thus the
identification is given by the biholomorphism
\begin{align}
\label{identify}
\begin{split}
 \gamma:\mathcal W(u)\setminus\{y=0\}
 &\longrightarrow\mathcal W(u)\setminus\{x=0\},\\
 (p,x,y)&\longmapsto
 (G(p),1/y,u\,y\circ\vphi(G(p))).
\end{split}
\end{align}
Its inverse takes $(p,x,y)$ to
$(G^{-1}(p),u\vphi(G^{-1}(p))x,1/x)$.

Since a step forward followed by a step backward
returns us to the same point, a shortest chain of
identifications can only move in one direction.
In particular, no two distinct points in the same
copy are identified. Since we are gluing by
biholomorphisms between open sets, each copy of
$\mathcal W(u)$ embeds as an open subset of
$\widetilde V(u)$ and provides local holomorphic
coordinates. In these coordinates $\Pi$ is clearly
holomorphic and $T$ is a biholomorphism. Furthermore,
$\widetilde V(u)$ is connected since consecutive
copies have nonempty intersection.

For the remainder of the proof we will use two
simple estimates. Writing $(p',x',y')=\gamma(p,x,y)$,
we have by \eqref{identify} and \eqref{smallu}
\begin{align}\label{gammaest}
 |x'|=1/|y|, \quad |y'|\leq |y|/4.
\end{align}
The same estimates hold for $\gamma^{-1}$ with the
roles of $x$ and $y$ interchanged.

Denote the images of $Q$ and $\mathcal A(2)$ in the
$j$-th copy by $Q_j$ and $\mathcal A_j$, respectively.
We first claim that the sets $Q_j$ cover $\widetilde V(u)$.
Indeed, given a point in any copy of $\mathcal W(u)$
with $|y|>1$, we can move forward one copy by applying
$\gamma$. We now have $|x'|<1$ and $|y'|\leq|y|/4$.
If $|y'|>1$, we repeat the argument. After finitely
many steps we arrive at a point with both coordinates
of norm at most $1$. If $|x|>1$, we move backward
using $\gamma^{-1}$ instead.

We next observe that
\begin{align*}
 \mathcal A_j\cap\mathcal A_\ell=\varnothing
 \quad \text{ if } \ |j-\ell|\geq2.
\end{align*}
Indeed, suppose that $\mathcal A_j\cap\mathcal A_{j+m}$
is nonempty for some $m\geq 2$. After cancelling
consecutive applications of $\gamma$ and $\gamma^{-1}$
in either order, we see that there must be a point
$(p,x,y)\in\mathcal A(2)$ such that
$\gamma^m(p,x,y)\in\mathcal A(2)$.
Writing $(p',x',y')=\gamma^{m-1}(p,x,y)$, we have
\begin{align*}
 |y'|\leq 4^{-(m-1)}|y|<1/2.
\end{align*}
Consequently, the $x$-coordinate of $\gamma^m(p,x,y)$
has norm $1/|y'|>2$, a contradiction.

We can now show that $\widetilde V(u)$ is Hausdorff.
Since the $\mathcal A_j$ form an open cover by Hausdorff
sets and only consecutive members intersect, it suffices
to separate two distinct points lying in consecutive
copies. By \eqref{gluing}, the graph of the identification
is closed in $\mathcal A(2)\times\mathcal A(2)$, so we
can choose open neighborhoods of the two representatives
whose product misses this graph. Their images in
$\widetilde V(u)$ are then disjoint.

To see that the action is free and properly discontinuous,
let $K$ be a compact subset of $\widetilde V(u)$
and cover $K$ by finitely many of the $\mathcal A_j$.
Since $T$ shifts the indices by one, $T^\ell(K)$
is disjoint from $K$ for all sufficiently large
$|\ell|$. This proves that the action is properly
discontinuous. For freeness, suppose that $T^m(p)=p$
for some $m\ne 0$. Then $T^{km}(p)=p$ for every
$k\in\ZZ$, contradicting the preceding observation
with $K=\{p\}$.

Finally, since $T(Q_j)=Q_{j+1}$ and the $Q_j$ cover
$\widetilde V(u)$, every orbit meets $Q_0$. Thus
$q(Q)=V(u)$, which proves both compactness of $V(u)$
and surjectivity of $q$. Moreover, $q$ is a local
biholomorphism since it is the restriction of the
covering mapping $\widetilde q$ to an open subset.

It remains to determine which points of $Q$ are
identified by $q$. Suppose that two distinct points
of $Q$ have the same image under $q$. Their
representatives in $Q_0$ lie in the same $T$-orbit,
so $Q_0\cap T^m(Q_0)=Q_0\cap Q_m\ne\varnothing$
for some $m\ne 0$. Since $Q_j\subset\mathcal A_j$,
we must have $|m|=1$. Thus the two points are
identified by a single application of $\gamma$ or
its inverse. By \eqref{gammaest}, a point of $Q$ is
mapped into $Q$ by $\gamma$ if and only if $|y|=1$.
Thus we are simply identifying the circle $|y|=1$
over $p$ with the circle $|x|=1$ over $G(p)$, as claimed.
\end{proof}

We emphasize that the auxiliary Hermitian metric $h$
was used only to describe a fundamental domain and to
prove Proposition~\ref{quotient}. For fixed $u$, the
complex structures on $\widetilde V(u)$ and $V(u)$
are independent of this choice.

We will see in Lemma~\ref{generator} that under the
hypotheses of Section~\ref{topology}, the infinite
cyclic covering $\widetilde q$ is the universal cover
of $V(u)$. Notice, however, that $q$ is not a covering.
Indeed, for $p\in C$, the point $q(p,0,0)$ has a unique
preimage under $q$, whereas every point of $q(\partial Q)$
has at least two.

\subsection{The $\CC^*$-action on $V(u)$}

We next describe how multiplication by a nonzero complex
number in the fibers of $M$ gives an action on $V(u)$.
In particular, we will see how the two curves $D$ and $E$
mentioned in the introduction arise.

\begin{proposition}
\label{actionV}
There is a holomorphic $\CC^*$-action on $V(u)$ whose
infinitesimal generator $Z$ vanishes precisely along a
curve $D$ biholomorphic to $C$. If $G$ has a fixed point
$p_0$ outside $C$ and $\vphi(p_0)=1$, then one of the
orbits is the elliptic curve
$E=q(\pi^{-1}(p_0))\simeq\CC^*/u^\ZZ$.
\end{proposition}

\begin{proof}
The $\CC^*$-action on $\mathcal W(u)$ given by
\begin{align*}
 a\cdot(p,x,y)=(p,ax,a^{-1}y)
\end{align*}
commutes with $\gamma$, so it descends to $V(u)$.
Its infinitesimal generator is
\begin{align}\label{field}
 Z=x\frac{\p}{\p x}-y\frac{\p}{\p y}.
\end{align}
Since $q$ is a local biholomorphism,
$Z$ vanishes precisely at the images of the points
$(p,0,0)$ with $p\in C$. Each of these points forms an
equivalence class by itself, so $p\mapsto q(p,0,0)$
identifies $C$ biholomorphically with $D$.

If $G(p_0)=p_0$ and $\vphi(p_0)=1$, the identification
on $\pi^{-1}(p_0)$ is simply $x\mapsto x/u$. Thus the
annulus over $p_0$ closes up to give the elliptic curve
$E$, on which $\CC^*$ acts transitively. Since $p_0\notin C$,
the curves $D$ and $E$ are disjoint.
\end{proof}

\section{Meromorphic functions}\label{alg}

In this section we suppress the dependence on $u$.
Recall that $\pi:\mathcal W\to S$ is the projection.
Although this projection does not descend to $V$, if $g$
is a meromorphic function on $S$ satisfying $g\circ G=g$,
then $\pi^*g$ does descend to $V$, since the identification
\eqref{identify} covers $G$. We will show that every
meromorphic function on $V$ arises in this way.

\subsection{The $\CC^*$-action on meromorphic functions}

Denote the field of meromorphic functions on a compact
connected complex manifold $Y$ by $\mathcal M(Y)$.
Let $a_t$ denote the action of $t\in\CC^*$ on $V$ given
in Proposition~\ref{actionV}, and let $K=\mathcal M(V)$.
We first use the existence of a fixed point of this
action to prove the following lemma.

\begin{lemma}\label{rationalfiber}
For any $f\in K$, the meromorphic function
$(t,v)\mapsto f(a_t(v))$ on $\CC^*\times V$ is a
rational function of $t$ with coefficients in $K$.
\end{lemma}

\begin{proof}
By the theorem of Siegel-Remmert-Thimm
\cite[Theorem~2.2.11]{MM}, $K$ is finitely generated
over $\CC$. Choose generators $f_1,\ldots,f_r$
and let $L_d$ be the vector space spanned by the monomials
in the $f_i$ of degree at most $d$. For each $t\in\CC^*$,
the function $a_t^*f$ is a quotient of two elements of
$L_d$ for some $d$. Since $\CC^*$ is uncountable, we can
fix a single $d$ for which this holds for infinitely
many $t$.
Let $b_1,\ldots,b_N$ be a basis of $L_d$. Thus for
each such $t$, the $2N$ meromorphic functions
\begin{align*}
 b_1,\ldots,b_N,\quad b_1a_t^*f,\ldots,b_Na_t^*f
\end{align*}
are linearly dependent over $\CC$.

Near any point $p \in D$, there exist local holomorphic
coordinates centered at $p$ for which the action is given by
\begin{align*}
 (x,y,z)\longmapsto(tx,t^{-1}y,z).
\end{align*}
Write $f=g/h$, where $g$ and $h$ are
holomorphic germs at $p$. Multiply the $b_i$ by a common
denominator to obtain holomorphic germs $B_i$ at $p$.
Clearing denominators, we see that for infinitely many $t \in \CC^*$, the following 
$2N$ holomorphic germs at $p$
\begin{align*}
 B_i(x,y,z)h(tx,t^{-1}y,z), \quad B_i(x,y,z)g(tx,t^{-1}y,z),
\end{align*}
for  $1\leq i \leq N$, are linearly dependent over $\CC$.

The advantage of working at a fixed point $p$ is that all the
Taylor coefficients of these germs are Laurent polynomials
in $t$. Consequently, every $2N \times 2N$ minor of the
matrix of Taylor coefficients vanishes identically,
since it vanishes for infinitely many $t$. Thus the
germs are linearly dependent over $\CC(t)$. 

Notice that the $b_i$ remain linearly independent over
$\CC(t)$, as can be seen by clearing denominators and
comparing coefficients of powers of $t$. Consequently,
the resulting relation must involve at least one of
the $b_i a_t^*f$, so we can solve for $a_t^*f$ to obtain
\begin{align*}
 a_t^*f=\frac{\sum_{i=1}^N p_i(t)b_i}
              {\sum_{i=1}^N q_i(t)b_i},
\end{align*}
where $p_i,q_i\in\CC(t)$. The identity theorem gives
the desired equality on $\CC^*\times V$.
\end{proof}

\subsection{The algebraic dimension}

We will now use Lemma~\ref{rationalfiber} to show that
every meromorphic function on $V$ is invariant under
the $\CC^*$-action. Denote the subfield of $G$-invariant
meromorphic functions on $S$ by $\mathcal M(S)^G$.

\begin{theorem}
\label{merfield}
For $V$ as in Section~\ref{construction}, we have
an isomorphism of fields
\begin{align*}
 \mathcal M(S)^G\simeq\mathcal M(V),
\end{align*}
where $g$ corresponds to $f$ if $q^*f=\pi^*g$.
\end{theorem}

\begin{proof}
We have already observed that $\mathcal M(S)^G$ is
naturally a subfield of $\mathcal M(V)$. Let $f$ be a
nonzero meromorphic function on $V$. By
Lemma~\ref{rationalfiber}, we can expand $a_t^*f$ in a
formal Laurent series at $t=0$,
\begin{align*}
 a_t^*f=\sum_{m\geq m_0}f_mt^m, \quad f_m\in\mathcal M(V).
\end{align*}
Comparing coefficients of $t^m$ in the group law
$a_s^*a_t^*f=a_{st}^*f$ gives
\begin{align}\label{weight}
 a_s^*f_m=s^mf_m
\end{align}
for every $s\in\CC^*$.

We claim that $f_m=0$ unless $m=0$. To see this,
suppose that $f_m\ne0$. Recall that the open subset
$x\ne0$ of $\mathcal W$ is the complement of the zero
section in $M$, which we denote by $M^\times$.
In a local frame for $M$, \eqref{weight} implies that
on $M^\times$ we have
\begin{align*}
 q^*f_m(p,x)=b_m(p)x^m,
\end{align*}
since the quotient by $x^m$ is invariant under
multiplication of $x$ by any nonzero complex number.
Here $b_m$ is meromorphic on the domain of the chosen
frame, as can be seen by restricting this quotient
to a general slice $x=x_0\ne0$.
If we multiply the local frame of $M$ by a holomorphic
unit $\lambda$, then $x$ is replaced by $\lambda^{-1}x$,
so $b_m$ is replaced by $\lambda^m b_m$. Thus $b_m$
defines a meromorphic section of $M^{-m}$.

Now recall the mapping \eqref{bundlemap} with which
we started the construction. For $p\notin C$ and $w\ne0$,
the mapping \eqref{identify} identifies the vector $u\vphi(p)w$ over $p$ with the vector $w$
over $G(p)$. Consequently,
\begin{align*}
 b_m(p)(u\vphi(p))^m=b_m(G(p)).
\end{align*}
Both sides are meromorphic sections of $(G^*M)^{-m}$,
so this equality holds on all of $S$. Taking divisors,
we obtain
\begin{align}\label{orbitdivisor}
 G^*\operatorname{div}(b_m)-\operatorname{div}(b_m)=mC.
\end{align}
Since $G$ simply permutes the irreducible curves on $S$,
the sum of the coefficients of the divisor on the
left-hand side is zero. The sum on the right-hand side
is $m$. Thus $m=0$, as claimed.

Consequently, $a_t^*f=f_0$ as rational functions of
$t$, and taking $t=1$ gives $f=f_0$.
The above argument with $m=0$ shows that
$b_0$ is a meromorphic function on $S$ satisfying
$b_0\circ G=b_0$, and that $q^*f=\pi^*b_0$ on
$M^\times$, hence on all of $\mathcal W$ by the
identity theorem.
\end{proof}

We next give a sufficient condition for the algebraic
dimension of $V$ to be zero. Notice that it only involves
the orbit of the curve $C$.

\begin{corollary}\label{divisor}
If the curves $G^j(C)$, $j\in\ZZ$, are all distinct, then
$a(V)=0$. In particular, this holds if $C^2>0$.
\end{corollary}

\begin{proof}
Let $c=c_1(M)$. Notice that if $P$ is any $G$-invariant
divisor on $S$, then
\begin{align}\label{invariantintersection}
 P\cdot C=P\cdot(c-G^*c)=P\cdot c-(G^{-1})^*P\cdot c=0.
\end{align}

Suppose that the curves $G^j(C)$ are all distinct. By
Theorem~\ref{merfield}, it suffices to show that any
$G$-invariant meromorphic function $g$ on $S$ is constant.
If $g$ were nonconstant, its pole divisor $P$ would be a
nonzero $G$-invariant effective divisor on $S$. Since $P$ has
only finitely many irreducible components, $C$ cannot be a
component of $P$. By \eqref{invariantintersection} and positivity
of local intersection numbers, $P$ is disjoint from $C$.
Consequently, $g$ is holomorphic in a neighborhood of $C$, so
its restriction to $C$ is constant, say $g|_C=a$. But then the
zero divisor of $g-a$ contains every curve $G^j(C)$, which is
impossible.

Finally, if there were only finitely many distinct curves in the
orbit of $C$, their sum would be a $G$-invariant effective
divisor $P$ containing $C$ with multiplicity one. By
\eqref{invariantintersection} we would have $0=P\cdot C\geq C^2$.
\end{proof}

\section{Hopf transformations}
\label{hopf}
Recall that blowing up a complex threefold along an
elliptic curve replaces the curve by a ruled surface,
without changing the biholomorphism class of its
complement. In Subsection~\ref{hopfgeneral}, we describe
a non-K\"ahler analogue of this construction, which we
call a \emph{Hopf transformation}. The elliptic curve
is replaced by a \emph{linear Hopf surface}, that is,
a quotient of $\CC^2\setminus\{0\}$ by the group
generated by a linear contraction.
In contrast to the usual blow-up, however, there is no
holomorphic blow-down mapping. Indeed, since the
fundamental group of a linear Hopf surface is infinite
cyclic, any holomorphic mapping from such a surface to
an elliptic curve has cyclic image on fundamental groups.
Consequently, it lifts to a holomorphic mapping to either
$\CC$ or $\CC^*$, and is therefore constant by the maximum principle.

\subsection{The general construction}
\label{hopfgeneral}
Our motivation comes from Tsuji's construction of complex
structures on $S^3\times S^3$ in
\cite[(1.11)--(1.12)]{Tsuji}. In Tsuji's setting,
the elliptic curve admits a holomorphic tubular neighborhood. 
That is, there exists an identification of the elliptic
curve with the zero section of its normal bundle which
extends to a biholomorphism of neighborhoods.
We present a generalization of his construction assuming only
that the normal bundle of the elliptic curve is flat.
For this, we first recall the notion of a flat holomorphic vector
bundle over a Riemann surface.

\begin{definition}
A holomorphic vector bundle $F$ over a Riemann surface
$E$ is called \emph{flat} if it admits a holomorphic
connection. 
\end{definition}
Note that the curvature of any such connection is a
holomorphic $2$-form with values in $\End(F)$, and
therefore vanishes for dimensional reasons. We can now
state our general result on Hopf transformations.

\begin{theorem}\label{hopftransform}
Let $V$ be a compact complex threefold containing a smooth
elliptic curve $E$ whose holomorphic normal bundle is flat.
Then for each pair of nonnegative integers $N_1,N_2$,
there is a compact complex threefold $X_{N_1,N_2}$
containing a smooth divisor $H_{N_1,N_2}$ such that
\begin{enumerate}[label=\textup{(\roman*)}]
\item $X_{N_1,N_2}\setminus H_{N_1,N_2}$ is
biholomorphic to $V\setminus E$.
\item $H_{N_1,N_2}$ is a linear Hopf surface.
\item The surfaces $H_{N_1,N_2}$ are pairwise
non-biholomorphic.
\end{enumerate}
\end{theorem}

\begin{proof}
We divide the proof into three main steps. In the first step,
we carry out the Hopf transformation on the normal bundle
of $E$. In the second step, we use a smooth tubular neighborhood
mapping to perform the same operation on $V$ in the smooth
category. The third and most delicate step is to show that the
complex structure on $V\setminus E$ extends across
the Hopf surface. We outline this last step below, deferring the
analytic details to Appendix~\ref{hopfappendix}.

\medskip
\noindent\textit{1. The Hopf transformation of the normal bundle.}
Write the elliptic curve $E$ as
\begin{align*}
 E=\CC/(2\pi i\ZZ+\ell_E\ZZ),
\end{align*}
where $\Real\ell_E>0$, and let $\rho=e^{\ell_E}$.
The change of variables $t=e^\eta$ identifies
$\CC/2\pi i\ZZ$ with $\CC^*$ and takes translation
by $\ell_E$ to multiplication by $\rho$. Thus in
multiplicative notation we have
\begin{align*}
 E=\CC^*/\langle\rho\rangle,
\end{align*}
where $\langle\rho\rangle$ denotes the multiplicative
subgroup of $\CC^*$ generated by $\rho$. We would
like to obtain a corresponding presentation of the
normal bundle $N_{E/V}$ as a quotient of the trivial
bundle over $\CC^*$. 
Since $N_{E/V}$ is flat, its pullback to the universal
cover of $E$ admits a parallel holomorphic frame.
In this frame, the normal bundle is obtained from
$\CC^2\times\CC$ by taking the quotient by the group
generated by the two transformations
\begin{align}
\label{trans1}
 (v,\eta)&\longmapsto(A_1v,\eta+2\pi i),\\
\label{trans2}
 (v,\eta)&\longmapsto(A_2v,\eta+\ell_E),
\end{align}
where $A_1,A_2\in\GL(2,\CC)$ are commuting matrices.
We first take the quotient by the transformation~\eqref{trans1}.
To obtain fiber coordinates which are invariant under
this transformation, we choose a matrix $P$ satisfying
\begin{align*}
 e^{2\pi iP}=A_1,\quad PA_2=A_2P.
\end{align*}
To see that such a choice is possible, suppose first
that $A_1$ has distinct eigenvalues. Since $A_2$
commutes with $A_1$, both matrices are diagonal in
an eigenbasis of $A_1$, and we can choose $P$ to be
diagonal in the same basis. If $A_1$ has a repeated
eigenvalue $\lambda$, write
\begin{align*}
 A_1=\lambda(I+N),\quad N^2=0.
\end{align*}
Choosing $\alpha\in\CC$ such that
$e^{2\pi i\alpha}=\lambda$, we can then take
\begin{align*}
 P=\alpha I+\frac{1}{2\pi i}N,
\end{align*}
since $e^N=I+N$ and $N$ commutes with $A_2$.
The change of variables
\begin{align*}
 z=e^{-\eta P}v,\quad t=e^\eta
\end{align*}
is invariant under the transformation~\eqref{trans1} and
identifies the quotient by this transformation with
$\CC^2\times\CC^*$. Since $P$ commutes with $A_2$,
the transformation \eqref{trans2} becomes
\begin{align*}
 (z,t)\longmapsto(Rz,\rho t),\quad
 R=e^{-\ell_E P}A_2.
\end{align*}
We have therefore obtained the presentation
\begin{align}\label{normalmodel}
 N_{E/V}\simeq\mathcal N_R=
 \frac{\CC^2\times\CC^*}
 {\langle(z,t)\mapsto(Rz,\rho t)\rangle}.
\end{align}

Note that there is some freedom in the choice of $R$. Indeed, if
we replace $z$ by $t^mz$, where $m$ is an integer, then
the new fiber coordinate transforms by
\begin{align*}
 (\rho t)^mRz=\rho^mR(t^mz).
\end{align*}
Thus we can replace $R$ by $\rho^mR$ without changing the
holomorphic vector bundle. If $R$ has distinct eigenvalues,
we can choose an eigenbasis and make this change separately
in the two coordinates. If $R$ has a repeated eigenvalue,
we use the same power of $t$ in both coordinates.
Each multiplication by $\rho$ increases the absolute value
of an eigenvalue by a factor of $|\rho|$, so we can arrange
that both absolute values lie strictly between $|\rho|^{-8}$
and $|\rho|^{-6}$. Let $\lambda_1,\lambda_2$ denote the eigenvalues of $R$,
ordered so that $|\lambda_1|\geq|\lambda_2|$. Choose
an eigenvector corresponding to $\lambda_1$ and extend
it to a basis of $\CC^2$. In this basis, we have
\begin{align}\label{hopfbounds}
 R=\begin{pmatrix}\lambda_1&R_{12}\\0&\lambda_2\end{pmatrix},
 \quad |\rho|^{-8}<|\lambda_2|\leq|\lambda_1|<|\rho|^{-6}.
\end{align}
We fix this presentation of the normal bundle for the
rest of the proof. The reason for these bounds will become clear
in Appendix~\ref{hopfappendix}.

Following Tsuji, we remove the zero section $z=0$
in \eqref{normalmodel} and extend the identification
from $(\CC^2\setminus\{0\})\times\CC^*$ to
$(\CC^2\setminus\{0\})\times\CC$. The quotient of
the newly added locus $t=0$ will be a Hopf surface.
Before extending the identification, we can multiply
the two fiber coordinates by integral powers of $t$,
just as we did in obtaining \eqref{hopfbounds}.
Although this has no effect on the quotient for
$t\ne0$, it can change the Hopf surface obtained
at $t=0$. This gives rise to our two twisting
parameters. More precisely, fix $N_1,N_2$ and let
\begin{align*}
 a=N_1+N_2, \quad b=N_1+2N_2, \quad B(t)=\diag(t^a,t^b).
\end{align*}
Introduce new coordinates $s=(s_1,s_2)$ by writing
\begin{align*}
 z=B(t)s=(t^as_1,t^bs_2).
\end{align*}
If $(z',t')=(Rz,\rho t)$, then $B(\rho t)s'=RB(t)s$.
Consequently, the identification becomes
\begin{align}\label{hopfaction}
 \gamma(s,t)=(A(t)s,\rho t), \quad
 A(t)=B(\rho t)^{-1}RB(t)
 =\begin{pmatrix}
 \rho^{-a}\lambda_1&\rho^{-a}R_{12}t^{b-a}\\
 0&\rho^{-b}\lambda_2
 \end{pmatrix}.
\end{align}
The point of requiring $b\geq a$ is that the upper right
entry is holomorphic at $t=0$. Since the diagonal entries
are nonzero constants, $\gamma$ extends to a biholomorphism
of $(\CC^2\setminus\{0\})\times\CC$.
To see that $\gamma$ generates a free and properly
discontinuous action, notice that for $t\ne0$ we have
\begin{align*}
 \gamma^j(s,t)=\big(B(\rho^jt)^{-1}R^jB(t)s,\rho^jt\big).
\end{align*}
Thus the matrix acting on $s$ is given by
\eqref{hopfaction} with $\rho$ and $R$ replaced by $\rho^j$
and $R^j$, respectively. This formula for the entries
of the matrix holds also at $t=0$. Since $R^j\to0$ as
$j\to\infty$, the $s$-coordinate of $\gamma^j(s,t)$
tends to zero uniformly on compact sets. But on any
compact subset of $(\CC^2\setminus\{0\})\times\CC$,
the norm of $s$ is bounded away from zero. Thus only
finitely many translates of a compact set can meet it,
and there are no periodic points.

We thus obtain a complex threefold $Y$ containing a linear
Hopf surface $H$ given by
\begin{align}\label{Hopf}
 Y=\frac{(\CC^2\setminus\{0\})\times\CC}
 {\langle\gamma\rangle},
 \quad H=\{t=0\}=
 \frac{\CC^2\setminus\{0\}}{\langle A(0)\rangle},
\end{align}
where we have suppressed the dependence on $N_1$ and
$N_2$. For $t\ne0$, the change of coordinates $z=B(t)s$
gives a biholomorphism
\begin{align}
\begin{split}
\label{puncturedmodel}
 \psi_0:Y\setminus H & \longrightarrow\mathcal N_R\setminus E,\\
 [s,t] &\longmapsto[B(t)s,t],
\end{split}
\end{align}
so the biholomorphism class of $Y\setminus H$ is
independent of the two twisting parameters. 

Before proceeding with the construction of $X$, we can
already verify~(iii) for the Hopf surfaces which
we will glue in. In fact, we will show that the
biholomorphism class of $H$ in \eqref{Hopf} determines
both twisting parameters. To see this, consider two linear Hopf surfaces with
contracting generators $L$ and $L'$. Any biholomorphism
between them lifts to a biholomorphism $f$ of their
common universal cover $\CC^2\setminus\{0\}$. By Hartogs'
theorem, both $f$ and its inverse extend across the
origin, so $f$ extends to a biholomorphism of $\CC^2$
fixing the origin. Since $f$ induces an isomorphism
of the two groups of covering transformations, we have
\begin{align*}
 f\circ L=(L')^{\pm1}\circ f.
\end{align*}
Differentiating at the origin, we see that $L$ is
conjugate to either $L'$ or $(L')^{-1}$. The latter
is impossible since both $L$ and $L'$ are contractions.
Returning to \eqref{Hopf}, we see that the eigenvalues of $A(0)$ are
\begin{align*}
 \rho^{-a}\lambda_1, \quad \rho^{-b}\lambda_2.
\end{align*}
By \eqref{hopfbounds} and $a\leq b$, their absolute values
are in nonincreasing order. Since $\rho$ and $R$ are fixed,
these absolute values determine $a$ and $b$, and hence
$N_1$ and $N_2$.

\medskip
\noindent\textit{2. The smooth gluing.}
We would now like to replace a tubular neighborhood of
$E$ in $V$ by a neighborhood of $H$ in $Y$. For this,
we first need to understand what happens under the
biholomorphism \eqref{puncturedmodel} as we approach $H$.

Choose a Hermitian metric on $\mathcal N_R$ and denote
the fiber norm by $\nu$. Using \eqref{puncturedmodel},
we can regard $\nu$ as a function on $Y\setminus H$.
We will show that $\nu$ extends continuously to $Y$
by setting $\nu=0$ along $H$. To see this, fix a point $[s_0,0]\in H$. 
Since the quotient mapping
in \eqref{Hopf} is a local biholomorphism, we can
work in a small coordinate neighborhood of $(s_0,0)$.
We will estimate $\nu([s,t])$ as $t\to0$, uniformly
for $s$ near $s_0$. 
By \eqref{puncturedmodel}, the
image of $[s,t]$ in $\mathcal N_R$ is represented by
$(B(t)s,t)$. 
The difficulty with this representative
is that as $t\to0$, the second coordinate leaves
every compact subset of $\CC^*$. However, since
$|\rho|>1$, for each $t\ne0$ we can choose an integer
$j$ such that
\begin{align*}
 1\leq|\rho^jt|\leq|\rho|.
\end{align*}
By \eqref{normalmodel}, we can therefore use the
representative
\begin{align}\label{normalizedlift}
 (z,\tau)=(R^jB(t)s,\rho^jt).
\end{align}
The pullback of the Hermitian metric to the trivial
bundle over $\CC^*$ depends smoothly on $\tau$.
Consequently, by compactness of the annulus
$1\leq|\tau|\leq|\rho|$, there is a constant $C$
independent of $s$ and $t$ such that
\begin{align*}
 \nu([s,t])\leq C|z|
 \leq C\|R^j\|\,|B(t)s|.
\end{align*}
Since $a,b\geq0$, we have $|B(t)s|\leq|s|$ for
$|t|\leq1$. Furthermore, as $t\to0$, we have
$j\to\infty$, so that $R^j\to0$ by \eqref{hopfbounds}.
It follows that $\nu([s,t])\to0$ as $t\to0$,
uniformly for $s$ near $s_0$. This proves the
continuity of $\nu$ along $H$.

To carry out the smooth gluing, choose a smooth tubular
neighborhood mapping $\Phi$ from a neighborhood of the
zero section of $\mathcal N_R$ into $V$. We require
that $\Phi$ restrict to the identity on $E$ and that
its differential induce the identity on the normal
bundle of $E$ under the identification \eqref{normalmodel}.
For $\delta>0$ sufficiently small, let
\begin{align*}
 D_\delta=\{\nu\leq\delta\}\subset\mathcal N_R,
 \quad P_\delta=\{\nu\leq\delta\}\subset Y.
\end{align*}
We first show that $P_\delta$ is compact for all
sufficiently small $\delta$. To see this, choose a relatively
compact open neighborhood $W$ of $H$ in $Y$. Since
$\nu$ vanishes precisely along $H$, it has a positive
minimum on $\partial W$. Choose $\delta$ smaller than
this minimum. Now recall that
\begin{align*}
 \psi_0(P_\delta\setminus H)=D_\delta\setminus E.
\end{align*}
In particular, $P_\delta\setminus H$ is connected,
since it is identified with a punctured disc bundle
over $E$. By continuity of $\nu$ along $H$, the set
$P_\delta\setminus H$ meets $W$. Since it is connected
and does not intersect $\partial W$, it must lie
entirely in $W$. Thus $P_\delta$ is a closed subset of the compact
set $\overline W$ and is therefore compact.

We now remove the interior of $\Phi(D_\delta)$
from $V$ and glue in $P_\delta$, identifying the two
boundaries by $\Phi\circ\psi_0$. Since $\Phi\circ \psi_0$ is a 
diffeomorphism between open neighborhoods of the two boundaries,
we can use it to extend local coordinates on $V$
across the common boundary. 
The resulting smooth manifold $X$ is compact, because
it is the union of two compact manifolds with boundary.
By construction, $X$ contains $H$ and we have a
diffeomorphism
\begin{align}
\label{psi}
 \psi:X\setminus H\longrightarrow V\setminus E
\end{align}
given by $\Phi\circ \psi_0$ on $P_\delta\setminus H$ and
by the identity on the remainder of $X$. It remains
to show that the complex structure induced by $\psi$
extends across $H$.

\medskip
\noindent\textit{3. Extension of the complex structure.}
Denote the complex structures on $V$ and $Y$ by $J_V$
and $J_0$, respectively, and let $J=\psi^*J_V$ on
$X\setminus H$. In Appendix~\ref{hopfappendix}, we
will show that $J$ extends to an integrable complex
structure on $X$ by setting $J=J_0$ along $H$.
Furthermore, the resulting holomorphic coordinates
are of class $C^{2,\alpha}$ with respect to the smooth
structure constructed in Step~2, for any $0<\alpha<1$.
We have thus obtained a compact complex threefold $X$.
By the definition of $J$ on $X\setminus H$, the mapping
$\psi$ is a biholomorphism, proving~(i). Since
$J=J_0$ along $H$, the inclusion of the linear Hopf
surface $H$ of \eqref{Hopf} into $X$ is a holomorphic
embedding, proving~(ii). Finally, (iii) was established
in Step~1. 
\end{proof}

We will use the following lemma in Section~\ref{replacement}
to recover the parameter $u$ from the pair $(H,N_{H/X})$.
\begin{lemma}\label{normalH}
In the notation of the proof of Theorem~\ref{hopftransform},
the natural identification of $N_{H/X}$ with $N_{H/Y}$
is holomorphic. In particular,
\begin{align*}
 N_{H/X}\simeq N_{H/Y}\simeq
 \frac{(\CC^2\setminus\{0\})\times\CC}
 {\langle(s,v)\mapsto(A(0)s,\rho v)\rangle}.
\end{align*}
\end{lemma}
The proof of this lemma is also deferred to Appendix~\ref{hopfappendix}.

\subsection{The plurigenera}
\label{plurigenera}
In this subsection, we show that Hopf transformations preserve the plurigenera.
\begin{proposition}\label{hopfplurigenera}
Let $X$ be obtained from $V$ by the Hopf transformation
of Theorem~\ref{hopftransform}. Then for every integer
$m\geq1$, there is a natural isomorphism
\begin{align*}
 H^0(V,K_V^{\ot m})\simeq H^0(X,K_X^{\ot m}).
\end{align*}
Furthermore, every holomorphic section of $K_X^{\ot m}$
vanishes along $H$. In particular, $\kappa(X)=\kappa(V)$
and $K_X$ has infinite order in $\Pic(X)$.
\end{proposition}

\begin{proof}
Recall that the mapping $\psi$ in \eqref{psi} is a
biholomorphism. Consequently, any holomorphic section
of $K_X^{\ot m}$ gives a holomorphic section of
$K_V^{\ot m}$ on $V\setminus E$. Since $E$ has complex codimension two
in $V$, this section extends holomorphically across $E$
by Hartogs' theorem.

Conversely, let $\Omega$ be a holomorphic section of
$K_V^{\ot m}$. We claim that $\psi^*\Omega$ extends
holomorphically across $H$ and vanishes there.
Choose Hermitian metrics on $X$ and $V$, and
denote the real Jacobian of $\psi$ with respect to the
corresponding volume forms by $J_\psi$. Recall that the
real Jacobian of a holomorphic mapping is the square of
the absolute value of its complex Jacobian determinant,
computed with respect to unitary frames. Consequently,
\begin{align*}
 |\psi^*\Omega|=(|\Omega|\circ\psi)J_\psi^{m/2}.
\end{align*}
Since $\Omega$ is bounded on the compact manifold $V$,
it suffices to show that $J_\psi$ tends to zero as we
approach $H$. 

To see this, let $\pi_R$ denote the quotient mapping in
\eqref{normalmodel}. Recall from \eqref{normalizedlift}
that in the smooth coordinates $(s,t)$ near $H$,
the mapping $\psi$ is given by
\begin{align}
\label{rescaledmap}
 (s,t)\longmapsto(R^jB(t)s,\rho^jt),
\end{align}
followed by $\Phi\circ\pi_R$. Here $j$ is chosen so
that $1\leq|\rho^jt|\leq|\rho|$, and we can keep $j$
locally fixed by working on a slightly larger annulus.
The differential of the mapping in \eqref{rescaledmap}
is block upper triangular, so its complex Jacobian
determinant is
\begin{align*}
 \rho^j\det(R^jB(t))=\rho^j(\det R)^jt^{a+b}.
\end{align*}
By \eqref{hopfbounds}, both eigenvalues of $R$ have
absolute value less than $|\rho|^{-6}$. Consequently,
for $|t|<1$ we have
\begin{align*}
 \big|\rho^j(\det R)^jt^{a+b}\big|\leq |\rho|^{-11j}.
\end{align*}
The real Jacobian of \eqref{rescaledmap} is therefore
bounded above by $|\rho|^{-22j}$, which tends to zero
as $t\to0$, since $j\to\infty$.
As we saw in the proof of Theorem~\ref{hopftransform},
$R^jB(t)s\to0$ as $t\to0$ for bounded $s$, while
$1\leq|\rho^jt|\leq|\rho|$. Thus for $|t|$ sufficiently
small, the image of \eqref{rescaledmap} lies in a
compact subset of the domain of $\Phi\circ\pi_R$,
on which its real Jacobian is bounded. Furthermore,
the change from the smooth coordinates $(s,t)$ to
holomorphic coordinates on $X$ is a $C^1$ diffeomorphism,
as we will see in Appendix~\ref{hopfappendix}.
It follows from the chain rule that
$J_\psi\leq C|\rho|^{-22j}$ for some constant $C$
independent of $j$. Thus $J_\psi\to0$ as $t\to0$.

By the removable singularities theorem, $\psi^*\Omega$
extends to a holomorphic section of $K_X^{\ot m}$
vanishing along $H$. The two constructions are inverse
to one another by the identity theorem, which proves
the asserted isomorphism. In particular, every
holomorphic section of $K_X^{\ot m}$ vanishes along $H$.
Since a trivial line bundle admits a nowhere vanishing
holomorphic section, it follows that $K_X^{\ot m}$ is
nontrivial for every $m\geq1$. Thus $K_X$ has infinite
order in $\Pic(X)$.
\end{proof}

\section{Applying the Hopf transformation}
\label{replacement}

We now return to the threefold $V(u)$ constructed in
Section~\ref{construction}. Suppose that $G$ has a fixed
point $p_0$ outside $C$, and recall that we have normalized
$\vphi$ so that $\vphi(p_0)=1$. We will apply
Theorem~\ref{hopftransform} to the elliptic curve $E$
corresponding to $p_0$.

Let $f$ denote the germ of $G^{-1}$ at $p_0$, and let
$A_0=f'(p_0)$. Choose a basis of $T_{p_0}S$ in which
$A_0$ is in Jordan normal form, and an upper triangular matrix $P_0$
satisfying
\begin{align}\label{logarithm}
 e^{2\pi iP_0}=A_0,
\end{align}
where the diagonal entries $\alpha_1,\alpha_2$ of $P_0$
satisfy $6<\Real\alpha_1\leq\Real\alpha_2<8$.
To see that this is possible, first suppose that $A_0$
is diagonalizable, with eigenvalues $\lambda_1,\lambda_2$.
Since $A_0$ is invertible, we may choose $\alpha_1,\alpha_2
\in\CC$ such that $e^{2\pi i\alpha_j}=\lambda_j$ for
$j=1,2$. By adding integers to $\alpha_1$ and $\alpha_2$
and interchanging the basis vectors if necessary, we may
arrange that $6<\Real\alpha_1\leq\Real\alpha_2<8$.
We then take
\begin{align*}
 P_0=\begin{pmatrix}
 \alpha_1 & 0\\
 0 & \alpha_2
 \end{pmatrix}.
\end{align*}
If $A_0$ is not diagonalizable, we have
\begin{align*}
 A_0=\begin{pmatrix}
 \lambda & 1\\
 0 & \lambda
 \end{pmatrix}.
\end{align*}
As above, choose $\alpha\in\CC$ such that
$e^{2\pi i\alpha}=\lambda$ and $6<\Real\alpha<8$.
In this case we take
\begin{align*}
 P_0=\begin{pmatrix}
 \alpha & \dfrac{1}{2\pi i\lambda}\\
 0 & \alpha
 \end{pmatrix}.
\end{align*}
Indeed, since $(A_0-\lambda I)^2=0$, we have
\begin{align*}
 e^{2\pi iP_0}
 =\lambda\left(I+\frac{1}{\lambda}(A_0-\lambda I)\right)
 =A_0.
\end{align*}
In either case, $(P_0)_{12}=0$ unless
$\alpha_1=\alpha_2$. We fix such a choice of $P_0$
independently of $u$, $N_1$ and $N_2$.

\begin{proposition}
\label{application}
For $u>0$ sufficiently small, the elliptic curve
$E\subset V(u)$ has a flat holomorphic normal bundle.
For each pair of nonnegative integers $N_1,N_2$, the
Hopf transformation along $E$ can be carried out to
give a compact complex threefold $X(u)=X_{N_1,N_2}(u)$
containing a smooth divisor $H$ with the following
properties.
\begin{enumerate}[label=\textup{(\roman*)}]
\item There is a biholomorphism $X(u)\setminus H\simeq V(u)\setminus E$.
\item $H$ is a linear Hopf surface.
The isomorphism class of the pair $(H,N_{H/X(u)})$
determines $u$, $N_1$ and $N_2$.
\item If $C$ has infinitely many distinct translates under
$G$, then $a(X(u))=0$.
\item The holomorphic $\CC^*$-action on $V(u)\setminus E$
extends to an effective holomorphic $\CC^*$-action
on $X(u)$ with fixed point set precisely $D$.
\end{enumerate}
\end{proposition}
\begin{proof}
Choose local holomorphic coordinates $z=(z_1,z_2)$
centered at $p_0$ corresponding to our chosen basis of
$T_{p_0}S$, and a local holomorphic frame for $M$ which has
unit norm at $p_0$. Since $p_0\notin C$, we can eliminate $y$ using
$xy=u\vphi(z)$. The inverse of \eqref{identify} is
then given by
\begin{align}\label{AB}
 (z,x)\longmapsto\big(f(z),u\vphi(f(z))x\big).
\end{align}
Along $z=0$, the $x$-direction is tangent to $E$, so
the term involving $d(\vphi\circ f)$ in the differential
of \eqref{AB} makes no contribution to the induced
mapping on the normal bundle. Since $\vphi(p_0)=1$,
we obtain
\begin{align}\label{normalE}
 N_{E/V(u)}\simeq
 \frac{\CC^2\times\CC^*}
 {\langle(v,x)\mapsto(A_0v,ux)\rangle}.
\end{align}
In particular, the holomorphic normal bundle is flat.

To apply Theorem~\ref{hopftransform}, we choose a
presentation of $E$ in which the real segment from $1$ to $u$
becomes the angular circle. Let
\begin{align}\label{periods}
 L=\log u,\quad \eta=\frac{2\pi i}{L}\log x,
 \quad \ell_E=-\frac{4\pi^2}{L}.
\end{align}
Multiplying $x$ by $u$ adds $2\pi i$ to $\eta$, while
adding $2\pi i$ to $\log x$ adds $\ell_E$ to $\eta$.
Consequently, $t=e^\eta$ identifies $E$ with
$\CC^*/\langle \rho\rangle$, where $\rho=e^{\ell_E}$.

Now make the change of variables in \eqref{normalE}
given by
\begin{align}\label{normalchange}
 w=e^{-\eta P_0}v, \quad t=e^\eta.
\end{align}
By \eqref{logarithm}, replacing $(v,x)$ by $(A_0v,ux)$
leaves $(w,t)$ unchanged. Changing the branch of $\log x$
by $2\pi i$ takes $(w,t)$ to $(\rho^{-P_0}w,\rho t)$.
Thus the normal bundle is of the form \eqref{normalmodel}
with
\begin{align*}
 R=\rho^{-P_0}.
\end{align*}
The eigenvalues of $R$ are $\rho^{-\alpha_1}$ and
$\rho^{-\alpha_2}$, which satisfy \eqref{hopfbounds} by
our choice of $P_0$.
Using the above identification of $N_{E/V(u)}$ with the
model $\mathcal N_R$ in \eqref{normalmodel}, we now carry
out the Hopf transformation as in the proof of
Theorem~\ref{hopftransform}.

There is one additional consideration in our application. 
Recall that in the proof of Theorem~\ref{hopftransform}, 
a tubular neighborhood mapping $\Phi$
was chosen. In order to prove~(iv), we will require $\Phi$ to 
be equivariant with respect to the circle subgroup of the $\CC^*$-action
in Proposition~\ref{actionV}. Since this action preserves
$E$, we can arrange this by averaging a Hermitian metric
on $V(u)$ over $S^1$ and taking $\Phi$ to be the normal exponential
mapping along $E$.
We thus obtain a threefold $X(u)$ containing a linear
Hopf surface $H$, together with the biholomorphism
in~(i).

To prove~(ii), suppose that $h:H\to H'$ is a
biholomorphism satisfying
\begin{align*}
 h^*N_{H'/X'}\simeq N_{H/X},
\end{align*}
where we use primes to denote the objects arising from
a second choice of $u$, $N_1$ and $N_2$.
Let $A$ and $A'$ denote the defining contractions of
$H$ and $H'$, respectively. As we saw in the proof
of Theorem~\ref{hopftransform}, the biholomorphism $h$
lifts to a biholomorphism $\tilde h$ of
$\CC^2\setminus\{0\}$ satisfying
\begin{align*}
 \tilde h(As)=A'\tilde h(s).
\end{align*}

The point is that we also know how the generators
act on the normal bundles. Indeed, by Lemma~\ref{normalH},
both normal bundles become trivial when pulled back
to the universal covers, and the lifted isomorphism
is therefore of the form
\begin{align*}
 (s,v)\longmapsto(\tilde h(s),g(s)v)
\end{align*}
for some nowhere vanishing holomorphic function $g$
on $\CC^2\setminus\{0\}$. Since the generators act
on the fibers by multiplication by $\rho$ and $\rho'$,
respectively, we have
\begin{align*}
 \rho\,g(As)=\rho'\,g(s).
\end{align*}
By Hartogs' theorem, both $g$ and $1/g$ extend
holomorphically across the origin. Thus ${g(0) \neq 0}$,
and evaluating the above identity at the origin
gives $\rho=\rho'$.
Since
\begin{align*}
 \rho=e^{-\frac{4\pi^2}{\log u}},
\end{align*}
we conclude that $u=u'$. Furthermore, since $P_0$
was fixed independently of the parameters, we
now have the same matrix $R=\rho^{-P_0}$ in both
constructions. Consequently, $N_1=N_1'$ and $N_2=N_2'$
by Theorem~\ref{hopftransform}~(iii).

To prove~(iii), let $f$ be a meromorphic function on
$X(u)$. By~(i), the restriction of $f$ to $X(u)\setminus H$
gives a meromorphic function on $V(u)\setminus E$. Since
$E$ has complex codimension $2$ in $V(u)$, this function
extends meromorphically to $V(u)$ by Levi's extension theorem~\cite[p.~185]{GR}.
Thus we have an inclusion
\begin{align*}
 \mathcal M(X(u))\hookrightarrow\mathcal M(V(u)).
\end{align*}
Part~(iii) now follows from Corollary~\ref{divisor}.

It remains to prove~(iv). Parametrize the circle
subgroup of $\CC^*$ by $e^{2\pi i\theta}$ and let
$\Theta$ denote its real infinitesimal generator.
In the presentation \eqref{normalE} of the normal bundle of $E$,
the induced circle action is given by
\begin{align*}
 (v,x)\longmapsto(v,e^{2\pi i\theta}x).
\end{align*}
By \eqref{periods}, this amounts to replacing $\eta$
by $\eta+\ell_E\theta$. Consequently, in the coordinates
\eqref{normalchange}, the action is given by
\begin{align*}
 (w,t)\longmapsto
 (e^{-\ell_E\theta P_0}w,e^{\ell_E\theta}t).
\end{align*}

By the equivariance of $\Phi$, we can use this
formula to compute $\Theta$ in the smooth coordinates
$(s,t)$ used to attach $H$. Substituting $w=B(t)s$
and differentiating with respect to $\theta$ at
$\theta=0$, we obtain
\begin{align*}
 \Theta(t)=\ell_E t, \quad
 \Theta(s)=-\ell_E
 \begin{pmatrix}
 \alpha_1+a & (P_0)_{12}t^{b-a}\\
 0 & \alpha_2+b
 \end{pmatrix}s.
\end{align*}
Since $b-a=N_2\geq0$, the vector field $\Theta$ extends
smoothly across $t=0$ in these coordinates.
Furthermore, since the above matrix is invertible
and $s\ne0$, the extended vector field is nowhere
vanishing along $H$.

On $X(u)\setminus H$ we have $\Theta^{1,0}=2\pi i Z$.
Consequently, $Z$ extends continuously across $H$
and hence holomorphically by the removable
singularities theorem. Since $X(u)$ is compact, the
holomorphic vector field $Z$ is complete. Its complex
flow has period $2\pi i$, since this holds on the
dense open subset $X(u)\setminus H$, and therefore
defines a holomorphic $\CC^*$-action on $X(u)$.
The claim about the fixed point set now follows
from Proposition~\ref{actionV}. Finally, the action is
effective since $\lambda\in\CC^*$ acts on the two normal
directions to $D$ by multiplication by $\lambda$ and
$\lambda^{-1}$, respectively.
\end{proof}

\section{Topology of the threefolds}
\label{topology}

We continue to use the notation of Proposition~\ref{application}.
In particular, $G$ has a fixed point $p_0$ which does not
lie on $C$. Let $k$ denote the genus of $C$.
Throughout this section, we assume that $S$ is
simply connected. We will omit the dependence on $u$
from the notation whenever there is no risk of confusion.
All homology groups in this section have integer
coefficients. Let $\Lambda=H_2(S,\ZZ)$ and
$\Gamma=(G^{-1})_*$. By Poincar\'e duality, $\Gamma$
corresponds to $G^*$ on $H^2(S,\ZZ)$.

Recall that $X\setminus H$ is biholomorphic to
$V\setminus E$. Consequently, $X/H$ and $V/E$ are
homeomorphic, since both spaces are the one-point
compactification of the same space. Since $H$ and $E$
are closed submanifolds, we have for all $j$
\begin{align}\label{relative}
 H_j(X,H)\simeq\widetilde H_j(X/H)
 \simeq\widetilde H_j(V/E)\simeq H_j(V,E).
\end{align}
This suggests that in order to determine the second
homology group of $X$, we should compute the second
relative homology group of the pair $(V,E)$.

\begin{lemma}\label{generator}
We have $\pi_1(V)=\ZZ$ and
\begin{align}
\label{relativeVE}
 H_2(V,E)\simeq
 \frac{\Lambda}{(1-\Gamma)\Lambda}\oplus\ZZ.
\end{align}
\end{lemma}

\begin{proof}
We divide the proof into five steps. In the first
step, we compute $\pi_1(V)$. In the remaining four
steps, we use the relative Mayer-Vietoris sequence
to compute $H_2(V,E)$.

\medskip
\noindent\textit{1. The fundamental group.}
Recall from Section~\ref{construction} that $Q$ is the
region $|x|,|y|\leq1$ in $\mathcal W$, and that $V$ is
obtained from $Q$ by identifying its two boundary components
via \eqref{identify}. We use $\pi$ also for the restriction
of the projection to $Q$. Denote the unit circle bundle
of $M$ by $T$, with projection $\pi_T:T\to S$. 
The boundary component $|x|=1$ of $Q$ is naturally
identified with $T$, since $y$ is determined by $p$
and $x$.

We first show that $\pi_*:\pi_1(Q)\to\pi_1(S)$ is an
isomorphism, without using the assumption that $S$ is
simply connected. Recall that over each point of $C$,
the fiber of $Q$ consists of two discs meeting at a
single point. Let
\begin{align*}
 B_C=\{x=0\}\subset Q.
\end{align*}
Since $x\otimes y=u\vphi(p)$, we see that $B_C$ is
the closed unit disc bundle of $(G^*M)^\vee$ restricted
to $C$. The complement $Q\setminus B_C$ deformation
retracts onto $T$ by the homotopy
\begin{align*}
 (p,x,y)\longmapsto(p,|x|^{-s}x,|x|^sy),
 \quad 0\leq s\leq1.
\end{align*}
Indeed, this preserves the equation $x\otimes y=u\vphi(p)$
and increases $|x|$ to $1$ while decreasing $|y|$,
so we remain in $Q$ throughout the deformation.
Choose a base point in $T$ over some $p\in C$.
Since $B_C$ has real codimension two, a standard
general position argument shows that any loop in $Q$
can be perturbed to miss $B_C$ and therefore moved
into $T$. The homotopy sequence of the circle bundle
$\pi_T:T\to S$ gives the exact sequence
\begin{align*}
 \pi_1(S^1)\longrightarrow\pi_1(T)
 \xrightarrow{(\pi_T)_*}\pi_1(S)\longrightarrow 1.
\end{align*}
Thus $(\pi_T)_*$ is surjective, and since $\pi_T$
is the restriction of $\pi$ to $T$, it follows that
$\pi_*$ is also surjective. To prove injectivity,
let $\alpha$ be a loop in $Q$ whose projection to $S$
is null-homotopic. As we saw above, $\alpha$ is
homotopic in $Q$ to a loop $\beta$ in $T$. Projecting
this homotopy to $S$, we see that $\pi_T\circ\beta$
is also null-homotopic. By exactness, $[\beta]$ lies
in the image of $\pi_1(S^1)$ in $\pi_1(T)$. In other
words, $\beta$ is homotopic in $T$ to a loop contained
in the fiber circle over $p$. Since this circle bounds
the disc $y=0$, $|x|\leq1$ in $Q$, it follows that
$\alpha$ is null-homotopic in $Q$. This proves that
$\pi_*:\pi_1(Q)\to\pi_1(S)$ is an isomorphism.

In our case, since $S$ is simply connected, so is $Q$.
Recall from Section~\ref{construction} that the infinite
cyclic covering $\widetilde V$ is obtained by taking
copies $Q_j$ of $Q$ indexed by $j\in\ZZ$ and identifying
the $y$-boundary of $Q_j$ with the $x$-boundary of
$Q_{j+1}$ by~\eqref{identify}. Since consecutive copies
intersect along a copy of $T$, which is connected,
the Seifert-van Kampen theorem implies that every
finite union of consecutive copies is simply connected.
As the $Q_j$ form a locally finite cover, every loop
in $\widetilde V$ is contained in such a finite union.
Thus $\widetilde V$ is the universal cover of $V$
and $\pi_1(V)=\ZZ$.

\medskip
\noindent\textit{2. The relative Mayer-Vietoris sequence.}
We now turn to the computation of $H_2(V,E)$. Since
$V$ is obtained by identifying the two boundary
components of $Q$, we will use the relative
Mayer-Vietoris sequence, keeping track of the elliptic
curve $E$ under this identification. Recall that $E$
is the elliptic curve corresponding to the fixed point
$p_0\notin C$. Choose a unit vector in $M_{p_0}$ to
identify this fiber with $\CC$. Before the identification
of the two boundary components of $Q$, the elliptic
curve $E$ is represented by the closed annulus
\begin{align*}
 Q_{p_0}=\{xy=u,\ u\leq |x|\leq1\}.
\end{align*}
For $p\in S$, let $T_p$ denote the fiber of $T$ over
$p$. Let $i_x,i_y:T\to Q$ denote the two parametrizations
of the boundary components, chosen so that $i_y(a)$ is
identified with $i_x(a)$ for each $a\in T$. Since
\eqref{identify} covers $G$, we have
\begin{align}\label{projform}
 \pi\circ i_x=\pi_T, \quad
 \pi\circ i_y=G^{-1}\circ\pi_T.
\end{align}
Since $G(p_0)=p_0$, both $i_x$ and $i_y$ take
$T_{p_0}$ into $Q_{p_0}$.

Insert a cylinder $T\times[0,1]$ between the two
boundary components of $Q$, together with the
corresponding cylinder $T_{p_0}\times[0,1]$ between
the two boundary circles of $Q_{p_0}$. If we slightly
enlarge $Q$ and the cylinder $T\times[0,1]$, their
intersection retracts, as a pair, onto two copies of
$(T,T_{p_0})$. Since $S$ is simply connected, the
homotopy sequence of the circle bundle used above
shows that the inclusion of $T_{p_0}$ into $T$ induces
a surjection on fundamental groups, and hence on first
homology groups. Consequently, $H_1(T,T_{p_0})=0$.
The relative Mayer-Vietoris sequence therefore reduces to
\begin{align}\label{relativeMV}
 H_2(T,T_{p_0})
 \xrightarrow{\ (i_x)_*-(i_y)_*\ }
 H_2(Q,Q_{p_0})\longrightarrow H_2(V,E)
 \longrightarrow0.
\end{align}
Indeed, the component of the Mayer-Vietoris mapping
corresponding to the cylinder takes a pair $(v,w)$
to $-(v+w)$. Since this mapping is surjective, we can
eliminate the cylinder summand by restricting to pairs
of the form $(v,-v)$, which gives the difference of
the two induced mappings in \eqref{relativeMV}.

It remains to compute the two relative homology groups
on the left of \eqref{relativeMV} and the mapping
between them.

\medskip
\noindent\textit{3. The pair $(T,T_{p_0})$.}
We will compute $H_2(T,T_p)$ for an arbitrary point
$p\in S$, since we will also need this computation
for $p\in C$. Let $\Delta_p$ denote the fiber disc
over $p$ in the closed unit disc bundle $D(M)$ of $M$.
By the relative Thom isomorphism,
\begin{align*}
 H_j(D(M),T\cup\Delta_p)\simeq H_{j-2}(S,\{p\}).
\end{align*}
Since $S$ is simply connected, the groups on the right
vanish for $j\leq3$. Consequently, projection induces
an isomorphism
\begin{align*}
 H_2(T\cup\Delta_p)\simeq H_2(S).
\end{align*}
Since $\Delta_p$ is contractible and collapsing
$\Delta_p$ in $T\cup\Delta_p$ amounts to collapsing
$T_p$ in $T$, we obtain
\begin{align}\label{relativeT}
 (\pi_T)_*:H_2(T,T_p)\simeq H_2(S,\{p\})\simeq\Lambda.
\end{align}

\medskip
\noindent\textit{4. The pair $(Q,Q_{p_0})$.}
We first show that projection induces an isomorphism
$\pi_*:H_2(Q)\to\Lambda$. Recall that since $\vphi$
vanishes simply along $C$, we can choose local
coordinates $(z_1,z_2)$ on $S$ in which the defining
equation of $\mathcal W$ is $xy=z_1$. Thus $(x,y,z_2)$
are local holomorphic coordinates on $\mathcal W$,
and $B_C$ is cut out transversely by $x=0$, even
where $y=0$. Moreover, $B_C$ meets $\partial Q$
transversely along its boundary $|y|=1$. Using the
deformation retraction of $Q\setminus B_C$ onto $T$,
together with excision and the Thom isomorphism,
we obtain
\begin{align}\label{Thom}
 H_j(Q,T)\simeq H_j(Q,Q\setminus B_C)
 \simeq H_{j-2}(B_C)\simeq H_{j-2}(C).
\end{align}

Now choose $p\in C$. The fiber disc $\Delta_p$ can
be identified with the disc $y=0$, $|x|\leq1$ in $Q$
over $p$. This disc meets $B_C$ transversely in one
point, so it represents a generator of
$H_2(Q,T)\simeq\ZZ$.
Since $H_1(T\cup\Delta_p,T)\simeq H_1(\Delta_p,T_p)=0$,
it follows from the exact sequence of the triple
$(Q,T\cup\Delta_p,T)$ that $H_2(Q,T\cup\Delta_p)=0$.
Consequently, in the composition
\begin{align*}
 H_2(T\cup\Delta_p)\longrightarrow H_2(Q)
 \xrightarrow{\ \pi_*\ }\Lambda,
\end{align*}
the first mapping is surjective. We showed above
that the composition is an isomorphism, so $\pi_*$
is also an isomorphism.

Since $Q$ is simply connected and $Q_{p_0}$ is an
annulus, the exact sequence of the pair $(Q,Q_{p_0})$
gives
\begin{align*}
 0\longrightarrow H_2(Q)\longrightarrow H_2(Q,Q_{p_0})
 \xrightarrow{\ \partial\ }H_1(Q_{p_0})
 \longrightarrow0.
\end{align*}
The projection to $S$ takes the entire annulus to $p_0$
and induces the isomorphism $H_2(Q)\simeq\Lambda$
proved above. Consequently,
\begin{align}\label{relativeQ}
 (\pi_*,\partial):H_2(Q,Q_{p_0})
 \longrightarrow\Lambda\oplus\ZZ
\end{align}
is an isomorphism, where we have identified
$H_2(S,\{p_0\})$ with $\Lambda$ and used the argument
of $x$ to identify $H_1(Q_{p_0})$ with $\ZZ$.

\medskip
\noindent\textit{5. The computation of $H_2(V,E)$.}
We now compute the first mapping in \eqref{relativeMV}
under the identifications \eqref{relativeT} and
\eqref{relativeQ}. By \eqref{projform}, its first
component is $1-\Gamma$. To determine the second
component, notice that the restrictions of $i_x$ and
$i_y$ to $T_{p_0}$ are given in the $x$-coordinate by
\begin{align*}
 x=e^{2\pi i\theta}, \quad x=ue^{2\pi i\theta},
\end{align*}
respectively. These two circles are homotopic in the
annulus $Q_{p_0}$. Consequently, for any
$v\in H_2(T,T_{p_0})$, naturality of the boundary
mapping gives
\begin{align*}
 \partial(i_x)_*v=(i_x)_*\partial v
 =(i_y)_*\partial v=\partial(i_y)_*v.
\end{align*}
Thus the second component of $(i_x)_*-(i_y)_*$ is
zero. Notice that we do not need the boundary mapping
$H_2(T,T_{p_0})\to H_1(T_{p_0})$ to be surjective.

We have therefore shown that the first mapping in
\eqref{relativeMV} is given by
\begin{align*}
 \Lambda\longrightarrow\Lambda\oplus\ZZ,\quad
 v\longmapsto((1-\Gamma)v,0).
\end{align*}
Taking the cokernel, we obtain
\begin{align*}
 H_2(V,E)\simeq
 \frac{\Lambda\oplus\ZZ}{(1-\Gamma)\Lambda\oplus\{0\}}
 \simeq\frac{\Lambda}{(1-\Gamma)\Lambda}\oplus\ZZ,
\end{align*}
which proves \eqref{relativeVE}.
\end{proof}

Recall that $X$ is obtained from $V$ by performing
a Hopf transformation along the elliptic curve $E$.
We next use Lemma~\ref{generator} to determine the
effect of this transformation on the fundamental
group and second homology group.

\begin{proposition}
\label{homologyX}
Suppose that $S$ is simply connected. Then $X$ is
simply connected, and
\begin{align}\label{cokerX}
 H_2(X)\simeq\Lambda/(1-\Gamma)\Lambda.
\end{align}
Furthermore, $\et(X)=2-2k$.
\end{proposition}

\begin{proof}
Let $U=X\setminus H=V\setminus E$. Since $E$ has real
codimension four, the inclusion $U\hookrightarrow V$
induces an isomorphism on fundamental groups by general
position. Thus $\pi_1(U)=\ZZ$ by Lemma~\ref{generator}.
Since the inclusion $U\hookrightarrow X$ induces a
surjection on fundamental groups, again by general
position, it suffices to show that a meridian of $H$
generates $\pi_1(U)$, as this meridian bounds a disc
in $X$.

In the smooth coordinates $(s,t)$ used to attach
$H$ in the proof of Theorem~\ref{hopftransform},
consider the circle
\begin{align*}
 s=s_0,\quad t=\rho^{-m}e^{2\pi i\theta},
 \quad 0\leq\theta\leq1,
\end{align*}
where $s_0\ne0$ is fixed and $m$ is a sufficiently
large positive integer. This is a meridian of $H$,
since it bounds a small disc in $X$ intersecting $H$
transversely at a single point. Our choice of radius
allows us to take $j=m$ in \eqref{normalizedlift},
so the image of this circle in $V\setminus E$ is
given by
\begin{align*}
 \Phi([R^mB(t)s_0,e^{2\pi i\theta}]).
\end{align*}
Since we can compute its homotopy class in $V$,
we can contract the fibers of $\mathcal N_R$ to the
zero section. This gives a homotopy in $V$ to the
circle in $E=\CC^*/\langle\rho\rangle$ parametrized
by $\tau=\rho^m t=e^{2\pi i\theta}$. Recall from
\eqref{periods} that, with the corresponding choice
of logarithm,
\begin{align*}
 \tau=\exp\left(\frac{2\pi i}{\log u}\log x\right).
\end{align*}
Thus in the original presentation of $E$, this circle
is precisely the path
\begin{align*}
 x=u^\theta,\quad 0\leq\theta\leq1,
\end{align*}
with its endpoints identified. In the annulus
$Q_{p_0}$, this path runs from the point $(x,y)=(1,u)$
on the $x$-boundary to the point $(x,y)=(u,1)$ on
the $y$-boundary. By \eqref{identify}, the latter
point is identified with the former in the next
copy of $Q$. Consequently, a lift of this loop to
the universal cover $\widetilde V$ joins a point
to its image under a generator of the group of deck
transformations. Thus the meridian generates
$\pi_1(U)$, and $X$ is simply connected.

To determine the second homology group of $X$, recall
that the linear Hopf surface $H$ is diffeomorphic to
$S^1\times S^3$. In particular, $H_2(H)=0$ and
$H_1(H)=\ZZ$. Since we have just proved that $X$ is
simply connected, the exact sequence of the pair $(X,H)$
gives
\begin{align*}
 0\longrightarrow H_2(X)\longrightarrow H_2(X,H)
 \longrightarrow\ZZ\longrightarrow0.
\end{align*}
Since $\ZZ$ is free, this sequence splits, so
by \eqref{relative} and \eqref{relativeVE}, we obtain
\begin{align*}
 H_2(X)\oplus\ZZ
 \simeq H_2(V,E)
 \simeq\frac{\Lambda}{(1-\Gamma)\Lambda}\oplus\ZZ.
\end{align*}
By the structure theorem for finitely generated abelian
groups, we can cancel the free summand on both sides
to obtain \eqref{cokerX}.

Finally, since $\et(H)=\et(E)=0$, we have
$\et(X)=\et(V)$ by \eqref{relative}. Since $T$ is
a circle bundle, $\et(T)=0$, so by \eqref{Thom},
\begin{align*}
 \et(Q)=\et(T)+\et(C)=\et(C).
\end{align*}
Identifying the two boundary components of $Q$
does not change the Euler characteristic since
$\et(T)=0$. Thus
\begin{align}
\label{Euler}
 \et(X)=\et(V)=\et(Q)=\et(C)=2-2k.
\end{align}
This completes the proof. 
\end{proof}

We would like to find examples for which $H_2(X)=0$.
By \eqref{cokerX}, this is equivalent to requiring that
$1-\Gamma$ be an integral isomorphism of $\Lambda$.
In other words, we are led to the condition
\begin{align}\label{detcondition}
 \det(1-G^*)=\pm1
\end{align}
on $H^2(S,\ZZ)$. This puts a very strong restriction
on the surface $S$.

\begin{corollary}\label{K3necessary}
Let $S$ be a simply connected compact complex surface,
and let $X$ be any of the threefolds obtained from $S$
as in Proposition~\ref{application}. If $H_2(X,\ZZ)=0$,
then $S$ must be a K3 surface.
\end{corollary}

\begin{proof}
By Proposition~\ref{homologyX}, the vanishing of $H_2(X,\ZZ)$
implies that $1-G^*$ is an isomorphism of $H^2(S,\ZZ)$.
Since $G$ is an automorphism, $G^*K_S\simeq K_S$.
Consequently,
\begin{align*}
 (1-G^*)c_1(K_S)=0,
\end{align*}
so $c_1(K_S)=0$ by \eqref{detcondition}.
Since $S$ is simply connected, we have $b_1(S)=0$.
Recall that a compact complex surface with even first
Betti number is K\"ahler (see, for example,
\cite[Theorem~11]{Buchdahl}). Thus $H^1(S,\OO_S)=0$
by the Hodge decomposition. The exponential sequence
then implies that $K_S$ is holomorphically trivial.
Thus $S$ must be a K3 surface.
\end{proof}

\section{McMullen's K3 surface}\label{mcmapplication}

By Corollary~\ref{K3necessary}, we are led to look for an
automorphism of a K3 surface satisfying \eqref{detcondition}. We will first describe such an
automorphism, and then show that on this particular K3
surface we can find smooth curves of every genus satisfying
the hypotheses of Section~\ref{topology}.

\subsection{The automorphism}
We use the example of McMullen in \cite[Theorem~8.1]{McM}.
In addition to the action on $H^2(S,\ZZ)$, we will need
to know how the automorphism acts on a holomorphic
$2$-form on $S$.

\begin{proposition}[McMullen]\label{McMullen}
There is a projective K3 surface $S$ with an automorphism $F$ satisfying
\begin{align}
\label{lattice}
 \det(1-F^*)=-1, \quad \tr(F^*)=1, \quad F^*\sigma=\xi\sigma,
\end{align}
where the determinant and trace are on $H^2(S,\ZZ)$, $\sigma$ is a nonzero holomorphic $2$-form on $S$, and $\xi$ is a primitive twelfth root of unity.
\end{proposition}

Recall that a Salem number is a real algebraic integer
$\lambda>1$ whose minimal polynomial has $\lambda^{-1}$
as a root, with all remaining roots lying on the unit
circle. By \cite[Theorem~8.1 and Table~11]{McM}, the characteristic
polynomial of $F^*$ on $H^2(S,\ZZ)$ is the product of
$x^4-x^2+1$ and the minimal polynomial of the smallest
Salem number of degree $18$. Multiplying these two
polynomials gives the particularly simple expression
\begin{align}
\label{chidef}
 \chi(x)=x^{22}-x^{21}-x^{12}+x^{11}-x^{10}-x+1.
\end{align}
In particular, $\det(1-F^*)=\chi(1)=-1$, and the coefficient
of $x^{21}$ gives $\tr(F^*)=1$. By the Lefschetz fixed point
theorem, $F$ has a fixed point $p_0$, since the Lefschetz
number is $3$.

We now take $G=F$ and show that for any smooth irreducible
curve $C$ on $S$, the construction in
Section~\ref{construction} produces a threefold $V$ of
algebraic dimension zero. For this we will use two further
consequences of the determinant condition
\eqref{detcondition}.

First, we need to find a line bundle $M$ satisfying
\eqref{line}. Since $H^1(S,\OO_S)=0$, the exponential
sequence identifies $\Pic(S)$ with
$H^2(S,\ZZ)\cap H^{1,1}(S)$ via $c_1$. By
\eqref{detcondition}, $1-G^*$ is an integral isomorphism
preserving the Hodge decomposition. Consequently, the
mapping
\begin{align*}
 M\longmapsto M\otimes(G^*M)^{-1}
\end{align*}
is an automorphism of $\Pic(S)$. In particular, there
is a unique line bundle $M$, up to isomorphism, whose
image is $\OO_S(C)$.

Second, we claim that the curves $G^j(C)$, $j\in\ZZ$,
are all distinct. Otherwise, we would have $G^m(C)=C$
for some positive integer $m$. If $m$ is the
smallest such integer, the effective divisor
\begin{align*}
 P=C+G(C)+\cdots+G^{m-1}(C)
\end{align*}
would be invariant under $G$. Consequently, its
cohomology class would lie in the kernel of $1-G^*$,
which is trivial by \eqref{detcondition}. On the other
hand, since $S$ is projective, we can choose an ample
divisor $A$ on $S$. Each of the curves $G^j(C)$ has
positive intersection with $A$, so $P\cdot A>0$,
a contradiction. Thus $a(V)=0$ by
Corollary~\ref{divisor}.

\begin{remark}
The construction also works for $G=F^{-1}$. Indeed,
the fixed points are the same and
\begin{align*}
 1-(F^{-1})^*=-(F^{-1})^*(1-F^*)
\end{align*}
is again an integral isomorphism. Furthermore,
$(F^{-1})^*\sigma=\xi^{-1}\sigma$, where $\xi^{-1}$
is again a primitive twelfth root of unity.
It is natural to consider other powers of $F$, but
we will not pursue here the number-theoretic question
of determining all integers $n$ for which $1-(F^n)^*$
is an integral isomorphism.
\end{remark}

\subsection{Curves on McMullen's K3 surface}
\label{highergenus}
It remains to show that on McMullen's K3 surface we
can find smooth irreducible curves of every genus
which miss the fixed point $p_0$.
\begin{proposition}
\label{curveexist}
For every integer $k\geq0$, there exists a smooth irreducible
curve $C$ of genus $k$ on $S$ which misses $p_0$ and
whose class is primitive in $H^2(S,\ZZ)$.
\end{proposition}

\begin{proof}
We will first determine the N\'eron-Severi lattice of
McMullen's K3 surface. Just after the proof of Theorem~8.1
in \cite{McM}, McMullen identifies the transcendental
lattice of $S$ as
\begin{align*}
 T(S)\simeq U\oplus U(13),
\end{align*}
where $U$ denotes the hyperbolic plane and $U(13)$ is
obtained by multiplying its intersection form by $13$.
We claim that
\begin{align}\label{NS}
 \NS(S)\simeq U(13)\oplus E_8(-1)\oplus E_8(-1).
\end{align}

To see this, recall that $\NS(S)$ is the orthogonal
complement of $T(S)$ in the K3 lattice
\begin{align*}
 H^2(S,\ZZ)\simeq U\oplus U\oplus U
 \oplus E_8(-1)\oplus E_8(-1).
\end{align*}
In particular, $\NS(S)$ has signature $(1,17)$.
Furthermore, since the K3 lattice is unimodular, the
discriminant forms of $\NS(S)$ and $T(S)$ are negatives
of one another.

Since $U$ is unimodular, the discriminant form of $T(S)$
is simply that of $U(13)$. Notice that $U(13)$ is
isomorphic to $U(-13)$ by changing the sign of one of
the standard generators. Consequently, its discriminant
form is isomorphic to its negative.
Since $E_8(-1)$ is unimodular, we conclude that the
lattices on both sides of \eqref{NS} have the same
signature and the same discriminant form. Finally, the
discriminant group has length $2$, while the rank of the
lattices is $18$. Thus uniqueness in the genus of an even
indefinite lattice in this range
\cite[Theorem~1.14.2]{Nik} gives \eqref{NS}.

Let $e,f$ be the standard generators of $U(13)$, with
$e^2=f^2=0$ and $e\cdot f=13$. By changing the signs of
both generators if necessary, we can assume that $h=e+f$
lies in the positive cone.
Recall that any nonzero integral class in the closure of
the positive cone can be made nef by applying reflections
in $(-2)$-classes. To see this, fix an ample class and
minimize the intersection with this class in the orbit
under such reflections. If the resulting class intersects
an irreducible curve negatively, then this curve has
self-intersection $-2$, and reflecting in this curve
decreases the intersection with the ample class.
Applying this argument to $h$, and making the same change
of marking in \eqref{NS}, we can therefore assume that
$h=e+f$ is nef.

In the case $k=0$, since $(e-f)^2=-26$, any $(-2)$-class
perpendicular to $h$ lies in one of the two $E_8(-1)$
summands. Choose a class of square $-2$ in each of these
summands. Up to sign, both classes are effective by
Riemann-Roch. Since $h$ is nef, every irreducible
component of either of these effective divisors is
perpendicular to $h$. By the Hodge index theorem, each
such component has negative self-intersection and is
therefore a smooth rational curve by adjunction.
Consequently, we can find a smooth rational curve whose
class lies in the first $E_8(-1)$ summand and another
whose class lies in the second. Since the two summands
are orthogonal, these curves are disjoint. Thus at least
one of them does not contain $p_0$, and we take $C$ to
be this curve. Its class is automatically primitive since
$C^2=-2$.

For $k\geq1$, in view of the adjunction formula, we would
like to find a primitive class $L_0\in\NS(S)$ satisfying
\begin{align*}
 L_0^2=2k-2.
\end{align*}
We will also arrange that $L_0\cdot f=13$. The point
of this additional condition is that the intersection
of $f$ with any class in $\NS(S)$ is divisible by $13$,
which we will use below to establish base point freeness.

Let $t=k-1$. Since $(e+tf)^2=26t$, it suffices to find
a vector $v$ in one of the $E_8(-1)$ summands with
$v^2=-24t$. By Lagrange's four-square theorem, we can
write
\begin{align*}
 12t=a_1^2+a_2^2+a_3^2+a_4^2
\end{align*}
for some integers $a_1,a_2,a_3,a_4$. Recall that in the
standard realization of $E_8$, every integral vector
whose coordinates have even sum belongs to $E_8$.
Thus we can simply take
\begin{align*}
 v=(a_1,-a_1,a_2,-a_2,a_3,-a_3,a_4,-a_4).
\end{align*}
Regarding $v$ as an element of $E_8(-1)$, we obtain
the desired class
\begin{align*}
 L_0=e+tf+v.
\end{align*}
The coefficient of $e$ shows that $L_0$ is primitive
in $\NS(S)$, hence also in $H^2(S,\ZZ)$ since $\NS(S)$
is a primitive sublattice. By construction,
\begin{align*}
 L_0^2=2t, \quad L_0\cdot h=13(1+t)>0.
\end{align*}
Thus $L_0$ lies in the closure of the positive cone,
and by the above argument we can apply reflections
in $(-2)$-classes to obtain a primitive nef class $L_1$.

If $k=1$, we have simply started with $L_0=e$, and
the primitive nef class $L_1$ of square zero gives a
base-point-free pencil of elliptic curves
\cite[Chapter~2, Proposition~3.10]{Huy}.

For $k>1$, $L_1$ is big and nef. Let $f_1$ denote
the image of $f$ under the same reflections which
take $L_0$ to $L_1$. Since these reflections are
integral isometries, $f_1$ is a primitive isotropic
class in the closure of the positive cone satisfying
\begin{align*}
 L_1\cdot f_1=13, \quad  f_1\cdot D\in13\ZZ, 
\end{align*}
for every $D\in\NS(S)$.

Suppose that $|L_1|$ has a base point. By
\cite[Chapter~2, Corollary~3.15~(ii) and footnote~4
on p.~31]{Huy}, we can write $L_1=mE+B$, where $E$
is a smooth elliptic curve, $B$ is a smooth rational
curve, $E\cdot B=1$, and $m\geq2$. Notice that we can
rewrite this as
\begin{align*}
 L_1=(m-1)E+(E+B).
\end{align*}
The two classes $E$ and $E+B$ both have square zero
and lie in the closure of the positive cone. Furthermore,
since $E\cdot(E+B)=1$, both classes are primitive.

We claim that $f_1$ has strictly positive intersection
with both of these classes. Indeed, two nonzero isotropic
classes in the closure of the positive cone have
nonnegative intersection, with equality only if they
are proportional. By primitivity, equality would
therefore imply that $f_1$ coincides with one of the
two classes, in which case its intersection with the
other would be $1$, contrary to divisibility by $13$. Consequently,
\begin{align*}
 13=L_1\cdot f_1
 =(m-1)E\cdot f_1+(E+B)\cdot f_1
 \geq13m,
\end{align*}
a contradiction.

Thus $|L_1|$ is base point free. For $k>1$ it is
not composed with a pencil since $L_1^2>0$, so a
general member is smooth and irreducible by Bertini's
theorem. In either case we may choose a smooth
irreducible member $C$ missing $p_0$, and by adjunction
its genus is $k$.
\end{proof}

\subsection{The canonical bundle and plurigenera}
\label{canonical}

We have already used the fact that $1-G^*$ is an isomorphism
of $H^2(S,\ZZ)$ to find the line bundle $M$ and to show that
the curve $C$ has infinitely many distinct translates under
$G$. We will now make use of another property of McMullen's
automorphism, namely its action on a holomorphic $2$-form,
to determine the plurigenera of the resulting threefolds.

Fix an integer $k\geq0$ and a curve $C$ of genus $k$ as in
Proposition~\ref{curveexist}, and normalize the homomorphism
$\vphi:G^*M\to M$ so that $\vphi(p_0)=1$.
For each sufficiently small positive real number $u$,
let $V=V(u)$ be the threefold constructed in
Section~\ref{construction}. For each pair of nonnegative
integers $N_1,N_2$, let
$X=X_{N_1,N_2}(u)$ be obtained by applying the Hopf
transformation along the elliptic curve $E\subset V$
as in Proposition~\ref{application}.
By part~(iii) of that proposition, $a(X)=0$.

Recall from \eqref{lattice} that
\begin{align*}
 G^*\sigma=\xi\sigma,
\end{align*}
where $\sigma$ is a nowhere vanishing holomorphic $2$-form
on $S$ and $\xi$ is a primitive twelfth root of unity.
As a consequence of the following proposition, we will
also be able to recognize the Hopf surface $H$ from the
canonical bundle of $X$. This will allow us to apply
Proposition~\ref{application}~(ii) to distinguish the
resulting threefolds.

\begin{proposition}\label{canformula}
The canonical bundle of $V$ has order $12$ in $\Pic(V)$,
while the canonical bundle of $X$ has infinite order in
$\Pic(X)$. For every integer $m\geq1$, we have
\begin{align*}
 h^0(V,K_V^{\ot m})=h^0(X,K_X^{\ot m})=
 \begin{cases}
 1&\text{if }12\mid m,\\
 0&\text{otherwise}.
 \end{cases}
\end{align*}
In particular, $\kappa(V)=\kappa(X)=0$. Furthermore,
the zero set of any nonzero holomorphic section of
$K_X^{\ot 12}$ is precisely $H$.
\end{proposition}
\begin{proof}
We first show that $K_V^{\ot 12}$ is trivial by
constructing a nowhere vanishing holomorphic section.
To do this, we begin by trivializing the canonical
bundle of $\mathcal W(u)$. Recall from \eqref{Wdef}
that $\mathcal W(u)$ is a hypersurface in the total
space of $M\oplus(G^*M)^\vee$, with projection
$\pi:\mathcal W(u)\to S$. In local frames, the fiber
coordinates $x$ and $y$ satisfy $xy=u\vphi(p)$.
On the open set $x\ne0$, define the holomorphic
$3$-form
\begin{align*}
 \w=\pi^*\sigma\wedge\frac{dx}{x}.
\end{align*}
This definition is independent of the choice of local
frame for $M$, since changing the frame adds to $dx/x$
a $1$-form pulled back from $S$, which vanishes upon
wedging with $\pi^*\sigma$. On the open set $xy\ne0$,
logarithmic differentiation of the equation
$xy=u\vphi(p)$ shows that $dx/x+dy/y$ is also pulled
back from $S$. Consequently,
\begin{align*}
 \w=-\pi^*\sigma\wedge\frac{dy}{y},
\end{align*}
which extends $\w$ to the open set $y\ne0$.
It remains to show that $\w$ extends without zeros
across the locus $x=y=0$. In a local trivialization
near $C$, we can use $u\vphi$ as one of the coordinates
on the base, and the desired extension follows from
the identity
\begin{align*}
 d(xy)\wedge\frac{dx}{x}=dy\wedge dx.
\end{align*}
The mapping $\gamma$ in \eqref{identify} covers the 
automorphism $G$ of $S$, so we have
\begin{align*}
 \gamma^*(\pi^*\sigma)=\pi^*(G^*\sigma) =\xi\pi^*\sigma.
\end{align*}
Recalling that $x'=1/y$, we obtain
\begin{align*}
 \gamma^*\w=-\xi\pi^*\sigma\wedge\frac{dy}{y}
 =\xi\w.
\end{align*}
Since $\xi^{12}=1$, the form $\w^{\ot 12}$ descends
to a nowhere vanishing holomorphic section $\Omega$
of $K_V^{\ot 12}$, proving that this bundle is trivial.

We now determine the plurigenera of $V$. Taking tensor
powers of $\Omega$, we obtain a nonzero holomorphic
section of $K_V^{\ot m}$ whenever $12$ divides $m$.
We claim that, up to multiplication by a nonzero
constant, these are the only nonzero pluricanonical
sections on $V$. To see this, let $\tau$ be a nonzero holomorphic
section of $K_V^{\ot m}$. Since $\w$ is nowhere vanishing
on $\mathcal W(u)$, we can write
\begin{align*}
 q^*\tau=f\w^{\ot m}
\end{align*}
for some holomorphic function $f$ on $\mathcal W(u)$.
Using $q\circ\gamma=q$ and $\gamma^*\w=\xi\w$, we obtain
\begin{align*}
 \gamma^*f=\xi^{-m}f.
\end{align*}
Since $|\xi|=1$, $|f|$ descends
to a continuous function on $V$, and by compactness
of $V$, it attains its maximum at some
point $v_0\in V$. Therefore, $|f|$ attains
its maximum at every point of $q^{-1}(v_0)$, and since
$\mathcal W(u)$ is connected, the maximum
principle implies that $f$ is constant.
As $f$ is nonzero, we conclude that $\xi^m=1$, so
$12$ divides $m$. Furthermore, since
$q^*\Omega=\w^{\ot 12}$, we see that $\tau$ is
a constant multiple of $\Omega^{\ot m/12}$. This proves
the claimed formula for the plurigenera of $V$ and
shows that $K_V$ has order exactly $12$ in $\Pic(V)$.

We now address the claim regarding $X$. By Proposition~\ref{hopfplurigenera},
$X$ has the same plurigenera as $V$, and $K_X$ has
infinite order in $\Pic(X)$. In particular, we have
$\kappa(V)=\kappa(X)=0$.
Finally, $\psi^*\Omega$ is nowhere vanishing on
$X\setminus H$ and, by Proposition~\ref{hopfplurigenera},
extends to a holomorphic section of $K_X^{\ot 12}$
vanishing along $H$. Since $h^0(X,K_X^{\ot 12})=1$,
every nonzero holomorphic section of $K_X^{\ot 12}$
therefore has zero set precisely $H$.
\end{proof}

\subsection{Proof of Theorem~\ref{main}}
Recall that $G=F$ is McMullen's automorphism of the
K3 surface $S$, with fixed point $p_0$. For each
$k\geq0$, choose a smooth irreducible curve $C$ of
genus $k$ missing $p_0$ as in Proposition~\ref{curveexist}.
Fix also a matrix $P_0$ as in \eqref{logarithm}.
With these choices fixed, for each pair of nonnegative
integers $N_1,N_2$ and each sufficiently small $u>0$,
let $X=X_{k,N_1,N_2}(u)$ be the threefold obtained
by performing the Hopf transformation along the
elliptic curve $E\subset V(u)$ as in
Proposition~\ref{application}.

We first determine the diffeomorphism type of $X$.
Since $S$ is a K3 surface, it is simply connected.
Furthermore, $\det(1-G^*)=-1$ by \eqref{lattice},
so Proposition~\ref{homologyX} implies that $X$ is
simply connected and $H_2(X,\ZZ)=0$. 
By the universal coefficient theorem and Poincar\'e
duality, we have
\begin{align*}
 H_5(X,\ZZ)\simeq H^1(X,\ZZ)=0, \quad H_4(X,\ZZ)\simeq H^2(X,\ZZ)=0,
\end{align*}
and $H_3(X,\ZZ)\simeq H^3(X,\ZZ)$ is torsion free.
Consequently,
by \eqref{Euler},
\begin{align*}
 2-b_3(X)=\et(X)=2-2k,
\end{align*}
so $b_3(X)=2k$. Since $H^2(X,\ZZ/2\ZZ)=0$, $X$ is spin.
It now follows from Wall's classification~\cite{Wall}
that $X$ is diffeomorphic to $S^6$ if $k=0$ and to
$k\#(S^3\times S^3)$ if $k\geq1$. (In the case $k=0$,
$X$ is a homotopy $6$-sphere by Whitehead's theorem,
so the conclusion also follows from the work of
Kervaire and Milnor \cite{KM}.)

As we saw in Subsection~\ref{canonical}, $a(X)=0$.
By Proposition~\ref{canformula}, $\kappa(X)=0$ and $K_X$
has infinite order in $\Pic(X)$. This proves~(i).
By Proposition~\ref{actionV}, the curve $D$ is biholomorphic
to $C$. Since $D$ is disjoint from $E$, the Hopf transformation
leaves a neighborhood of $D$ unchanged, which proves~(ii).
Part~(iii) follows from Proposition~\ref{application}~(iv).

To prove~(iv), suppose that $f:X\to X'$ is a biholomorphism,
where $X'=X_{k,N_1',N_2'}(u')$. Let $H'$ denote the
corresponding Hopf surface in $X'$. By Proposition~\ref{canformula},
the zero set of any nonzero holomorphic section of
$K_X^{\ot 12}$ is precisely $H$, and similarly for $X'$.
Consequently, $f$ must take $H$ onto $H'$, and its
differential induces an isomorphism
\begin{align*}
 (f|_H)^*N_{H'/X'}\simeq N_{H/X}.
\end{align*}
By Proposition~\ref{application}~(ii), we conclude that
$N_1=N_1'$, $N_2=N_2'$ and $u=u'$. This completes the
proof of Theorem~\ref{main}.

\appendix
\section{Extending the complex structure}
\label{hopfappendix}

Recall that in attaching the Hopf surface $H$ we used
a smooth tubular neighborhood mapping $\Phi$ and
obtained a diffeomorphism
\begin{align*}
 \psi:X\setminus H\longrightarrow V\setminus E.
\end{align*}
We will show that the complex structure $J=\psi^*J_V$
extends across $H$ by setting $J=J_0$ along $H$, where
$J_0$ is the complex structure of our model $Y$.

\begin{proof}[Completion of the proof of Theorem~\ref{hopftransform}]
Work in local coordinates $(s,t)$ coming from $Y$ near
a point of $H$, so that $J_0$ is the standard complex
structure and $H$ is given by $t=0$. We take the coordinate
neighborhood small enough that $s$ remains bounded.
For each $t\ne0$, we choose an integer $j$ so that
$1\leq|\rho^jt|\leq|\rho|$. Recall from
\eqref{normalizedlift} that $\psi$ is then given by
\begin{align*}
 (z,\tau)=(R^jB(t)s,\rho^jt),
\end{align*}
followed by $\Phi\circ\pi_R$, where $\pi_R$ denotes
the quotient mapping in \eqref{normalmodel}.
Our strategy will be to compare $J$
and $J_0$ first in coordinates in which $\tau$ varies
in this fixed annulus, and then to return to the original
coordinates $(s,t)$.

Let $r=|\rho|^{-j}$, so that $r\leq |t|\leq |\rho|r$.
Throughout this appendix, estimates involving powers
of $r$ are understood as $r\to0$, or equivalently,
as $j\to\infty$. Although the choice of $j$ depends
on $t$, we can keep $j$ fixed when taking derivatives
near any given point with $t\ne0$ by allowing $\tau$
to vary in a slightly larger annulus. Since $t=\rho^{-j}\tau$, 
we can write
\begin{align*}
 z=R^jB(\rho^{-j}\tau)s=L_j\zeta, \quad
 L_j=R^jB(\rho^{-j}), \quad \zeta=B(\tau)s.
\end{align*}
The advantage of using $(\zeta,\tau)$ as coordinates
away from $H$ is that the mapping to the normal bundle
is now simply
\begin{align*}
 (\zeta,\tau)\longmapsto(L_j\zeta,\tau).
\end{align*}
In particular, the rescaling in the normal directions
is given by a constant matrix.

We first estimate the amount of contraction in the
normal directions. By \eqref{hopfbounds}, all eigenvalues
of $\rho^6R$ and $\rho^{-8}R^{-1}$ have absolute value
strictly less than one. Consequently, the positive
powers of both matrices converge to zero. Recalling
that $r=|\rho|^{-j}$, we therefore have
\begin{align*}
 \|R^j\|=O(r^6), \quad \|R^{-j}\|=O(r^{-8}).
\end{align*}
Furthermore, since $B(t)=\diag(t^a,t^b)$ with
$0\leq a\leq b$, we have
\begin{align*}
 \|B(\rho^{-j})\|=r^a, \quad \|B(\rho^{-j})^{-1}\|=r^{-b},
\end{align*}
where we use the Euclidean operator norm on matrices.
Consequently,
\begin{align}\label{Ljbound}
 \|L_j\|=O(r^{6+a}), \quad \|L_j^{-1}\|=O(r^{-8-b}).
\end{align}

We next choose local holomorphic coordinates
$(\hat z,\hat\tau)$ on $V$ adapted to the elliptic
curve $E$. We would like to arrange that along $E$
we have $\hat z=0$, $\hat\tau=\tau$, and that
$d\hat z$ induces the prescribed coordinates $z$
on the normal bundle. To see that this is possible,
start with any local holomorphic coordinates satisfying
the first two conditions. Along $E$, the holomorphic
frame of the conormal bundle given by $d\hat z$ differs
from the prescribed frame by an invertible holomorphic
matrix depending on $\tau$. We can therefore achieve
the last condition by multiplying $\hat z$ by a suitable
holomorphic matrix depending on $\hat\tau$. The terms
arising from differentiating this matrix vanish along
$E$ since $\hat z=0$ there.

We can cover the closed annulus by finitely many discs
whose closures lie in slightly larger discs on which the
projection to $E$ is one-to-one and such coordinates are
defined. Thus the estimates below can be taken uniform
over the annulus. In these coordinates the tubular
neighborhood mapping $\Phi$ is of the form
\begin{align*}
 \hat z=z+f(z,\tau), \quad \hat\tau=\tau+g(z,\tau),
\end{align*}
where
\begin{align*}
 f(z,\tau)=O(|z|^2), \quad g(z,\tau)=O(|z|).
\end{align*}
The first error is quadratic since $\Phi$ induces the
identity on the normal bundle. On the other hand, its
differential in the normal directions may have a nonzero
component tangent to $E$, which accounts for the linear
error in the second expression.

To compare the two complex structures, we undo the
rescaling in the holomorphic coordinates on $V$. More
precisely, since $j$ is locally fixed, the mapping
\begin{align*}
 \Psi_j&=(L_j^{-1}\hat z,\hat\tau)\circ\psi =\big(\zeta+L_j^{-1}f(L_j\zeta,\tau),
          \tau+g(L_j\zeta,\tau)\big)
\end{align*}
gives local $J$-holomorphic coordinates away from $H$.
If $\Phi$ were the identity in these coordinates, then
$\Psi_j$ would also be the identity. We would like to
show that $\Psi_j$ approaches the identity sufficiently
rapidly as $j\to\infty$. Since $J$ is determined by the
first derivatives of $\Psi_j$, we will need to estimate
$\Psi_j-\id$ in the $C^3$ norm in order to obtain a $C^2$
estimate for $J-J_0$. All derivatives here are taken
with respect to the real coordinates underlying
$(\zeta,\tau)$.

By Taylor's theorem in the real normal coordinates, $f$
is a sum of quadratic monomials in these coordinates with
smooth coefficients, and similarly for $g$ with linear
monomials. After substituting $z=L_j\zeta$, each real
component of $z$ is $O(r^{6+a})$ by \eqref{Ljbound},
since $\zeta=B(\tau)s$ remains bounded. Differentiating
such a component with respect to a real component of
$\zeta$ gives an entry of the real matrix of $L_j$, which
is again $O(r^{6+a})$. 
Here it is important that we are using $(\zeta,\tau)$
as independent coordinates. Thus the derivatives of
$L_j\zeta$ with respect to $\tau$ vanish, as do all
derivatives of order at least two. Moreover,
the smooth coefficients in the Taylor expansions have
uniformly bounded derivatives up to order three after
composition with $(\zeta,\tau)\mapsto(L_j\zeta,\tau)$.
Consequently,
\begin{align*}
 \|f(L_j\zeta,\tau)\|_{C^3}=O(r^{12+2a}), \quad
 \|g(L_j\zeta,\tau)\|_{C^3}=O(r^{6+a}).
\end{align*}
The important point is that the quadratic vanishing of
$f$ more than compensates for the growth of $L_j^{-1}$.
Indeed, by \eqref{Ljbound},
\begin{align*}
 \|L_j^{-1}f(L_j\zeta,\tau)\|_{C^3}
 =O(r^{-8-b}r^{12+2a})=O(r^{4+2a-b}).
\end{align*}

Here we see the reason for our choice of twisting
exponents. Returning to the $t$-coordinate will cost
us up to three powers of $r$. 
To ensure that the above error is $O(r^4)$, we
therefore impose $2a-b\geq0$.
We also required $b-a\geq0$ to ensure
that the upper right entry in \eqref{hopfaction} is
holomorphic at $t=0$. Taking
\begin{align*}
 N_1=2a-b, \quad N_2=b-a
\end{align*}
as our two nonnegative integers and solving for $a$ and
$b$ gives precisely $a=N_1+N_2$ and $b=N_1+2N_2$.

We have therefore shown that
$\|\Psi_j-\id\|_{C^3}=O(r^4)$. Since $(\zeta,\tau)$
are $J_0$-holomorphic coordinates and $\Psi_j$ gives
$J$-holomorphic coordinates, we have
\begin{align*}
 J=(D\Psi_j)^{-1}J_0D\Psi_j.
\end{align*}
Both $D\Psi_j$ and its inverse differ from the identity
by $O(r^4)$ in the $C^2$ norm. It follows that
$\|J-J_0\|_{C^2}=O(r^4)$ in the coordinates $(\zeta,\tau)$.
The same estimate holds in $(s,\tau)$ since the change
of variables $(s,\tau)\mapsto(B(\tau)s,\tau)$ and its
inverse have uniformly bounded derivatives through order
three for bounded $s$ and $\tau$ in the fixed annulus.

It remains to return to the original coordinates $(s,t)$.
Let $P_j$ denote the real differential of the linear mapping
\begin{align*}
 (s,t)\longmapsto(s,\rho^jt).
\end{align*}
Notice that $\|P_j\|=r^{-1}$ and $\|P_j^{-1}\|=1$.
Writing $K_j$ for the matrix of the endomorphism $J-J_0$
in the coordinates $(s,\tau)$, we have in the original
coordinates
\begin{align*}
 (J-J_0)(s,t)=P_j^{-1}K_j(s,\rho^jt)P_j.
\end{align*}
Thus we lose one power of $r$ in transforming the
endomorphism itself, and at most one additional power
of $r$ for each derivative. Since $r$ is comparable
to $|t|$, we obtain
\begin{align}\label{est}
 |D^\ell(J-J_0)|\leq C|t|^{3-\ell},
 \quad 0\leq\ell\leq2.
\end{align}

We therefore define $J=J_0$ along $H$. Taking successive
difference quotients in \eqref{est} shows that the first
and second derivatives of $J-J_0$ exist and vanish
along $H$. The estimate for $\ell=2$ gives continuity
of the second derivatives. Thus $J$ extends as a $C^2$
almost complex structure, and its Nijenhuis tensor
vanishes by continuity. In particular, $J$ is locally
of class $C^{1,\alpha}$ for every $0<\alpha<1$.
The Newlander-Nirenberg theorem in this regularity
class therefore gives local holomorphic coordinates
of class $C^{2,\alpha}$ (see
\cite[Theorem~1.1 and Proposition~5.1]{HT03}).
\end{proof}

\begin{proof}[Proof of Lemma~\ref{normalH}]
Recall that $J=J_0$ along $H$, so that the identification
of the normal bundles of $H$ in $X$ and $Y$ is complex
linear. We claim that this identification is holomorphic.
To see this, let $w$ be a local $J$-holomorphic defining
function for $H$. In the coordinates $(s,t)$, the
function $w$ is of class $C^{2,\alpha}$. Since $J=J_0$
along $H$, we have
\begin{align*}
 dw=\frac{\p w}{\p t}(s,0)\,dt
\end{align*}
along $H$, where the coefficient is nowhere vanishing.
It therefore suffices to show that this coefficient
is holomorphic in $s$. Since $\bar\p_J w=0$, it follows
from \eqref{est} that
\begin{align*}
 \bar\p_{J_0}w=O(|t|^3).
\end{align*}
Consequently, by taking difference quotients at $t=0$
and using the fact that $w$ is of class $C^2$, we have
\begin{align*}
 \frac{\p}{\p\bar s_i}
 \left(\frac{\p w}{\p t}(s,0)\right)
 =\left.\frac{\p}{\p t}
 \left(\frac{\p w}{\p\bar s_i}\right)\right|_{t=0}
 =0,
\end{align*}
for $i=1,2$.
Thus $dt$ gives a local holomorphic frame for the
conormal bundle of $H$ in $X$, just as it does in $Y$.
The formula for $N_{H/X}$ now follows from
\eqref{hopfaction}, since the generator $\gamma$
multiplies the $t$-coordinate by $\rho$.
\end{proof}

\bibliographystyle{amsplain}
\bibliography{K3_Surface_S6}
\end{document}